\documentclass{article}
\usepackage[T1]{fontenc}

\usepackage{microtype}
\usepackage{graphicx}
\usepackage{subcaption}
\usepackage{booktabs}
\usepackage{xcolor}
\usepackage{hyperref}

\usepackage[preprint]{icml2027}
\hypersetup{pdfsubject={Preprint}}
\usepackage{amsmath}
\usepackage{amssymb}
\usepackage{mathtools}
\usepackage{amsthm}
\usepackage{enumitem}
\usepackage{float}
\usepackage[capitalize,noabbrev]{cleveref}

\theoremstyle{plain}
\newtheorem{theorem}{Theorem}[section]
\newtheorem{proposition}[theorem]{Proposition}
\newtheorem{lemma}[theorem]{Lemma}

\theoremstyle{definition}

\theoremstyle{remark}

\newcommand{\E}{\mathbb{E}}
\newcommand{\R}{\mathbb{R}}
\newcommand{\sign}{\operatorname{sign}}
\newcommand{\clip}{\operatorname{clip}}
\newcommand{\NS}{\operatorname{NS}}
\newcommand{\Prob}{\mathbb{P}}

\newcommand{\Lone}{\lVert L\rVert_1}

\icmltitlerunning{Regret-Minimax Clipping}

\begin{document}

\twocolumn[
  \icmltitle{Regret-Minimax Clipping under Unknown Gradient Noise}

  \begin{icmlauthorlist}
    \icmlauthor{Elioth Sanabria}{lehigh}
  \end{icmlauthorlist}
  \icmlaffiliation{lehigh}{Department of Decision and Technology Analytics (DATA), Lehigh University}
  \icmlcorrespondingauthor{Elioth Sanabria}{els626@lehigh.edu}
  \icmlkeywords{optimization, minimax regret, gradient clipping, Muon, language models}

  \vskip 0.3in
]

\printAffiliationsAndNotice{}

\begin{abstract}
We study how a first-order optimizer should turn noisy observations into
bounded coordinate steps when the noise scale is unknown, and give a
regret-minimax theory. With a known scale, the
one-observation value is \(1/2\), attained by clipping; with an unknown scale,
it is \(1\) for one observation and \(3\sqrt3/8\) for two i.i.d.\
observations. The scale-free paired response
\((X+Y)/(|X|+|Y|)\) attains the two-observation value and gives \(1/2\) under
symmetric noise, while the minimax rule is not unique: under heterogeneous
symmetric noise the paired response progresses where \(\sign(X+Y)\) stalls.
An asymmetry barrier holds: every known-scale
minimax rule lies in a quadratic band, and a single two-point skew law makes
all such rules point uphill for gradients below \((\sqrt5-2)\sigma\), with an
odd soft clip attaining the threshold. Extending the regret criterion to
spectral constraints, we derive a minimax row-preconditioned polar update
under uncertainty about row signs. Scale invariance and monotonicity
characterize a family of power-law preconditioners, motivating Rhea, a
row-wise RMS-preconditioned Muon optimizer. In a 100M-parameter BPE TinyStories
study with three seeds, Rhea reaches \(1.2030\) at 1B tokens versus \(1.2077\)
for Muon and \(1.2450\) for AdamW, and is lowest at both the 500M and 1B
checkpoints.
\end{abstract}

\section{Introduction}\label{sec:intro}

A first-order optimizer observes a stochastic gradient
\(\hat g_t=\nabla f(\theta_t)+\xi_t\) and moves the parameters. The noisy
observation contains two qualitatively different pieces of information: its
direction, which tells the optimizer which way to move, and its magnitude,
which tells it how far to trust that direction. Sign-based methods such as
signSGD \citep{bernstein2018signsgd} discard the magnitude. Adam
\citep{kingma2015adam}, AdaBelief \citep{zhuang2020adabelief}, Lion
\citep{chen2023symbolic}, and Muon \citep{jordan2024muon,liu2025muon} adapt
the step size using a running estimate of the gradient or its scale. A common
alternative is to clip each coordinate at a threshold. The threshold carries
the units of a gradient, so its correct value is a property of the noise, not
of the optimizer alone. In practice the noise scale \(\sigma\) is unknown, and
choosing the threshold is part of the learning problem.

This paper isolates the scalar decision that underlies all of these methods.
Suppose that the true derivative is \(g\), that we observe
\(X=g+\xi\) with \(\E\xi=0\), and that we may take a step in a bounded box.
The best step in hindsight points in the direction of \(g\) with maximal
magnitude. The regret of a response \(c(X)\in[-1,1]\) is the loss of its step
relative to that oracle step. Minimizing the worst-case expected regret is a
distributionally robust regret optimization (DRRO) problem
\citep{bitar2024drro,sanabria2026protect,fiechtner2025wasserstein}. The
conditional version, in which the adversary chooses a distribution within a
variance ball around the observed gradient, is solved by a smooth response
known in dynamic programming and clipping. The fixed-law version, in which the
noise law is chosen once and then samples are drawn independently, is the
appropriate model for a training run. We solve the fixed-law version for
one observation with known or unknown scale and two i.i.d.\ observations
with unknown scale.

A minimax problem has two choices: when the adversary commits, and what it
knows. If the distribution is chosen after seeing the observation, the
minimax regret is conditional. If the law is fixed before sampling, the
worst-case expected regret is a classical moment problem. For fixed laws, a
known scale gives a sharp benchmark. An unknown scale is more difficult, and the question
is how much of that loss can be recovered from additional observations. Two
observations are available at no extra cost in a standard training step: they
are the gradients of the two microbatches used for gradient accumulation.

Our results answer this question in the cleanest possible setting. With a
known scale, the clipped response is minimax and its value is \(1/2\). Unknown
scale raises the one-observation value to \(1\); with two i.i.d.\
observations, the fixed-law value falls to \(3\sqrt3/8\), and the paired
response
\begin{equation}\label{eq:paired}
  c(X,Y)=\frac{X+Y}{|X|+|Y|}
        =\clip\!\left(\frac{X+Y}{|X-Y|},-1,1\right).
\end{equation}
attains it, with the clipped expression used for \(X\ne Y\) and
\(c(x,x)=\sign(x)\), \(\sign(0)=0\). The second identity exhibits the rule as a completely endogenous
clipping radius: it compares the sum of the observations with their
disagreement. Under symmetric noise the value is \(1/2\), the known-scale
benchmark; with two observations the paired response is again minimax. The
sign of the summed observation also attains the unrestricted
\(3\sqrt3/8\) value, so one-step regret does not select a unique optimizer.
The choice matters dynamically: for independent symmetric observations
\(X=g\pm2\) and \(Y=g\pm1\), with \(0<g<1/2\), the sign rule has zero expected
progress while the paired response has expected response \(g/3\).

The second half of the theory identifies an obstruction that no threshold can
remove. Every known-scale one-observation minimax response obeys
the quadratic band
\begin{equation}\label{eq:intro-band}
  x-\frac{x^2}{4}\;\le\; c(x)\;\le\; x+\frac{x^2}{4},
\end{equation}
where \(x\) is the observation in units of the noise scale. We give a single
unbiased two-point skew law under which every such rule points uphill for
\(0<g<(\sqrt5-2)\sigma\). An odd soft clip lies at the boundary of the band and
attains this sharp threshold. Thus asymmetry, not variance or heavy tails, can
reverse the expected update; a one-step minimax rule can be systematically
wrong over a non-negligible region of signal strengths. The lower bound is a
moment problem, and the constants in \cref{eq:intro-band,eq:paired} are sharp.

The scalar decision operates under a coordinatewise box constraint. Matrix
optimization replaces this constraint with an operator-norm constraint. The
resulting spectral regret problem admits a minimax row-weighted polar decision
under uncertainty about row signs. Scale invariance and monotonicity
characterize the power-law preconditioning family. Rhea implements the
power-law preconditioning family using observed row RMS and Newton--Schulz
orthogonalization.
Controlled quadratic experiments distinguish the scalar responses, and in a
100M-parameter BPE TinyStories study with three seeds, Rhea reaches \(1.2030\)
at 1B tokens versus \(1.2077\) for Muon and \(1.2450\) for AdamW, and is lowest
at both the 500M and 1B checkpoints.

\paragraph{Contributions.}
\begin{enumerate}[leftmargin=*,itemsep=1pt,topsep=2pt]
\item We give exact fixed-law minimax regret values for one observation
  with known or unknown scale and two i.i.d.\ observations with unknown
  scale. The two-observation
  problem admits the scale-free paired response \cref{eq:paired}; minimax
  regret is not unique, and the sign of the sum is not selected by one-step
  regret.
\item We establish an exact asymmetry barrier: every known-scale minimax
  response lies in the band \cref{eq:intro-band}; a single unbiased skew law makes
  all of them uphill below \((\sqrt5-2)\sigma\); the odd soft clip attains the
  threshold.
\item Appendix B connects the one-step theory to convergence under symmetric
  noise: a radius calibrated from half-batch differences yields an
  \(O(T^{-1/2})\) stationarity guarantee, while the asymmetry result explains
  where that guarantee reaches its boundary.
\item Controlled quadratic experiments distinguish the scalar responses and
  quantify the second-order cost of the updates.
\item We formulate spectral regret under an operator-norm constraint, prove a
  minimax row-weighted polar decision under uncertainty about row signs, and
  characterize the power-law preconditioning family. Rhea implements the
  power-law preconditioning family using observed row RMS and Newton--Schulz
  orthogonalization; a
  100M-parameter BPE TinyStories study evaluates its empirical performance
  against tuned AdamW and Muon.
\end{enumerate}

\Cref{sec:setup} sets up the regret problem. \Cref{sec:unknown} gives the
unknown-scale results and \cref{sec:asymmetry} the asymmetry barrier.
\Cref{sec:quadratic} reports the controlled test. \Cref{sec:empirical}
develops spectral regret and the power-law family, introduces Rhea, and reports
the 100M-parameter experiments.
\Cref{sec:related} reviews related work, \cref{sec:discussion}
discusses the implications, and the appendices contain the proofs and the
experimental details.

\section{Regret, ambiguity, and bounded steps}\label{sec:setup}

\subsection{The one-coordinate decision}

Let \(f:\R^n\to\R\) be the training objective, \(g_i=\partial_i
f(\theta)\), and suppose that at the current iteration coordinate \(i\)
observes
\[
  \hat g_i=g_i+\xi_i,
\]
with the noise law fixed before sampling. A step in a box is
\(u_i=-\eta c_i\), where \(\eta>0\) is the learning rate and
\(c_i\in[-1,1]\). The best step in hindsight is the oracle
\(u_i^*=-\eta\sign(g_i)\). Relative to this oracle, the regret of a response
\(c_i\) is
\begin{equation}\label{eq:regret}
  R(g_i,c_i)
  =g_i u_i+\eta|g_i|
  =\eta\bigl(|g_i|-g_i c_i\bigr).
\end{equation}
The regret is nonnegative for either sign of the derivative.
When \(g_i>0\), \cref{eq:regret} is
\(\eta g_i(1-c_i)\). A response is odd if \(c(-x)=-c(x)\), in which case the
analysis for negative \(g_i\) is the mirror image of the positive case. All
rules in this paper are odd, and all worst-case values are suprema; atoms at
zero are immaterial except at the attainable boundary discussed below.

Let \(\mathcal P_\sigma^0\) be the laws of \(\xi\) satisfying
\(\E[\xi]=0\) and \(\E[\xi^2]\le\sigma^2\), and let
\(\mathcal P_\sigma^{\rm sym}\subseteq\mathcal P_\sigma^0\) be the symmetric
laws. For one observation, define the normalized fixed-law regret
\begin{equation}\label{eq:fixed-regret}
  \mathcal R(c)
  =\sup_{\sigma>0,\; g>0,\; P\in\mathcal P_\sigma^0}
      \frac{g\bigl(1-\E_P[c(g+\xi)]\bigr)}{\sigma}.
\end{equation}
A known-scale response may depend on \(\sigma\), while a scale-free response
must satisfy
\(c(\lambda x)=c(x)\) for every \(\lambda>0\). In the two-observation problem
we use a scale-free response \(c(X,Y)\) satisfying
\(c(\lambda X,\lambda Y)=c(X,Y)\), which measures only the relative
magnitudes of the observations. This is the natural information constraint
when \(\sigma\) is unknown and the optimizer has no prior over its value.

\subsection{A conditional variance ball}\label{sec:conditional}

For comparison, suppose the adversary chooses the distribution of the true
gradient after seeing an estimate \(\hat g\), subject to
\(\E[(g-\hat g)^2]\le r^2\).  The regret-minimizing response is the smooth
rule
\begin{equation}\label{eq:phi}
  c_\varphi(\hat g)
  =\sign(\hat g)\,
    \varphi\!\left(\frac{|\hat g|}{r}\right),
\end{equation}
with \(\varphi(\rho)=\rho/\sqrt{1-\rho^2}\) for \(\rho<1/\sqrt2\) and
\(\varphi(\rho)=1\) otherwise.  The value and the dual argument are in
\cref{app:proof-conditional}.  This
is a conditional notion: the adversary moves with the estimate.  The
fixed-law problem below instead fixes the noise law before sampling, which is
the appropriate model for a training run.  The constants for the two
problems are not interchangeable.

\subsection{Fixed-law minimax: the known-scale benchmark}\label{sec:known}

We now take the noise law to be fixed before sampling. With a known scale,
the response may use \(\sigma\). The following is the benchmark for the rest
of the paper.

\begin{theorem}[Known-scale minimax]\label{thm:known}
For fixed \(\sigma>0\), over odd responses \(c_\sigma:\R\to[-1,1]\),
\[
  \inf_{c_\sigma}\ \sup_{g>0,\;P\in\mathcal P_\sigma^0}
  \frac{g\bigl(1-\E_P[c_\sigma(g+\xi)]\bigr)}{\sigma}
  =\frac12.
\]
The hard clip \(c_\sigma(z)=\clip(z/\sigma,-1,1)\) attains the value. The sign rule
\(c_\sigma(z)=\sign(z)\) has value \(1\).
\end{theorem}

The lower bound is obtained from the unbiased two-point laws at
\(g=\sigma\); the upper bound uses Scarf's bound for the clipped linear
function. A proof is in \cref{app:proof-known}. The sharp clip is the
one-step optimal response when the scale is known and the noise is unbiased
with finite variance. It does not need symmetry, and its value is \(1/2\)
in the symmetric subclass as well.

The conditional rule \cref{eq:phi} and the hard clip answer different
questions. The hard clip uses a known radius and attains \(1/2\) against a
fixed law. The smooth rule uses a known variance radius and is optimal for a
conditional ambiguity set. The next section removes the known scale and asks
what remains.

\section{Unknown noise scale and two observations}\label{sec:unknown}

The known-scale rate \(1/2\) is unavailable when \(\sigma\) is unknown. A
scale-free rule must decide from the observations alone. The cost of this
information loss is captured by the following minimax values.

\begin{theorem}[Unknown-scale minimax]\label{thm:unknown}
Let the noise be unbiased with finite variance, and restrict to scale-free odd
responses. The fixed-law minimax values are
\begin{itemize}[leftmargin=*,itemsep=1pt,topsep=2pt]
\item one observation, unknown scale: \(1\);
\item two independent identically distributed observations, unknown scale:
  \(3\sqrt3/8\) for laws in \(\mathcal P_\sigma^0\), and \(1/2\) for the
  symmetric subclass \(\mathcal P_\sigma^{\rm sym}\).
\end{itemize}
For two observations, the paired response
\[
  c(X,Y)=\frac{X+Y}{|X|+|Y|}
        =\clip\!\left(\frac{X+Y}{|X-Y|},-1,1\right).
\]
It attains both values, with the clipped expression used for \(X\ne Y\) and
\(c(x,x)=\sign(x)\), \(\sign(0)=0\).
The sign of the aggregated observation,
\(\sign(X+Y)\), also attains the unrestricted value \(3\sqrt3/8\), but the
paired response has better behavior under heterogeneous noise. With a single
observation, \(\sign(X)\) attains the value \(1\).
\end{theorem}

\Cref{tab:minimax} collects the fixed-law values together with the
known-scale benchmark of \cref{thm:known}. The two-observation value
\(3\sqrt3/8\) is strictly larger than the known-scale value \(1/2\) and
strictly smaller than the unknown-scale one-observation value \(1\):
observations recover part, but not all, of the information lost when the
scale is unknown. Under symmetric noise the two-observation value returns to
the known-scale benchmark \(1/2\). Symmetry therefore permits a better
minimax rate, while the unrestricted class pays for the possibility of skew.

\begin{table}[t]
  \centering\small
  \caption{Fixed-law minimax normalized regret. The known-scale row is
  \cref{thm:known}; the unknown-scale rows are \cref{thm:unknown}. A scale-free
  response may not depend on \(\sigma\).}
  \label{tab:minimax}
  \begin{tabular}{@{}lcc@{}}
    \toprule
    Information & finite-variance & symmetric\\
    \midrule
    1 obs., known scale & \(1/2\) & \(1/2\)\\
    1 obs., unknown scale & \(1\) & \(1\)\\
    2 i.i.d.\ obs., unknown scale & \(3\sqrt3/8\) & \(1/2\)\\
    \bottomrule
  \end{tabular}
\end{table}

\subsection{One observation: only the sign survives}

For one observation, every bounded odd scale-free response is a multiple of
the sign rule. Indeed, \(c(\lambda x)=c(x)\) for every \(\lambda>0\) makes
\(c\) constant on each positive ray, and oddness fixes it on negative rays.
For \(c(x)=a\sign(x)\), noiseless observations give normalized regret
\(g(1-a)/\sigma\) for \(g>0\). Finite risk therefore forces \(a=1\).
With equiprobable noise \(\xi=\pm\sigma\) and \(0<g<\sigma\), the
expected sign is zero. The regret \(g/\sigma\) tends to one as
\(g\uparrow\sigma\). Equation~\eqref{eq:sign-bound} gives the matching upper
bound. The result is the basic cost of not knowing the scale: without a
radius, the best a single bounded observation can do is the scale-free sign
rule.

\subsection{Two observations: the paired response}

Two observations reveal more than their individual signs. Let \(X,Y\) be
i.i.d.\ observations and consider
\[
  c(X,Y)=\frac{X+Y}{|X|+|Y|}
        =\clip\!\left(\frac{X+Y}{|X-Y|},-1,1\right).
\]
The clipped expression is used for \(X\ne Y\), and \(c(x,x)=\sign(x)\) with
\(\sign(0)=0\). The ratio has no continuous extension at the origin.
This response is odd and bounded by one. The second display in
\cref{thm:unknown} shows that \(c\) is a self-normalized clip.
The ratio
\[
  \frac{|X+Y|}{|X-Y|}
\]
plays the role of the signal-to-scale ratio in a fixed-law problem, but both
numerator and denominator are observed. The denominator \(|X-Y|\) is an
endogenous scale: it is large exactly when the observations disagree. This is
the completely endogenous radius referred to in \cref{sec:intro}. The paired
response uses no parameter and no estimate of \(\sigma\).

The value \(3\sqrt3/8\) is sharp. Its lower-bound sequence is a two-point
noise law that makes one observation nearly a tie while the other is far from
it: take \(g\uparrow\sigma/\sqrt3\), and let
\[
  \xi=
  \begin{cases}
    -\sigma/\sqrt3, & \text{with probability }3/4,\\
    3\sigma/\sqrt3=\sqrt3\,\sigma, & \text{with probability }1/4.
  \end{cases}
\]
The law has mean zero and variance \(\sigma^2\). As \(g\uparrow\sigma/\sqrt3\),
one observation approaches zero from the
negative side and the other approaches \(4\sigma/\sqrt3\). The paired
response is near \(-1\) when both observations are on the negative side and
near \(1\) in the three mixed or positive cases. Its expected response tends
to
\[
  \frac{9}{16}(-1)+\frac{6}{16}(1)+\frac{1}{16}(1)=-\frac18.
\]
With \(g/\sigma\uparrow1/\sqrt3\), the normalized regret is
\((1/\sqrt3)(1+1/8)=3\sqrt3/8\). Approaching from below makes the value at zero
irrelevant to this limit. \Cref{app:proof-unknown} proves the three upper
bounds using a two-mass reduction for the paired rule, conditional symmetry
for symmetric errors, and a graph degree variance bound for the sign of the
sum. The same sequence is extremal for \(\sign(X+Y)\), which is why both
rules attain the unrestricted value. Under i.i.d.\ symmetric laws, the lower bound
\(1/2\) is the known-scale benchmark, and the paired response attains it; a
Rademacher pair with \(g\to\sigma\) is the extremal example.

\begin{figure}[t]
  \centering
  \includegraphics[width=\columnwidth]{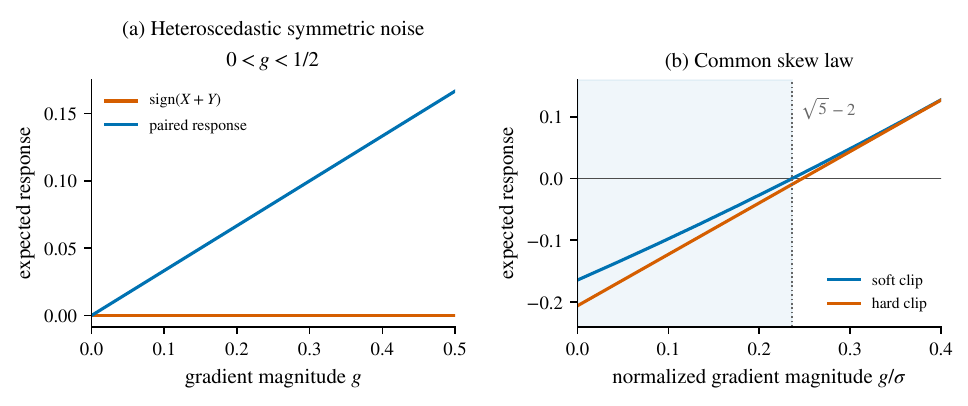}
  \caption{\textbf{(a)} Expected response under independent heteroscedastic
  symmetric observations \(X=g\pm2\), \(Y=g\pm1\), for \(0<g<1/2\).  The sign
  rule has zero expected progress; the paired response has expected response
  \(g/3\).  \textbf{(b)} Expected response under the common skew law
  \cref{eq:skew} for \(0\le g/\sigma\le0.4\).  While the low atom is
  nonpositive, every known-scale minimax one-observation rule is at or below
  the soft clip curve; all point uphill for
  \(g<(\sqrt5-2)\sigma\), where \(\sqrt5-2\approx0.236\).}
  \label{fig:theory}
\end{figure}

The two rules differ when the observations have different scales. Take
independent symmetric observations
\[
  X=g\pm2,\qquad Y=g\pm1,
\]
with the four sign combinations equally likely. For \(0<g<1/2\), the two sums
\(X+Y\) are positive in two cases and negative in two cases, so
\(\E[\sign(X+Y)]=0\). The paired response is not symmetric about zero: with
the sums \(2g\pm3\), \(2g\pm1\), and the corresponding absolute sums, its
expectation is
\[
  \E[c(X,Y)]
  =\frac14\!\left(
      1+\frac{2g+1}{3}+\frac{2g-1}{3}-1
    \right)
  =\frac{g}{3}.
\]
The sign rule makes no expected progress in this regime; the paired response
makes positive expected progress. The example is outside the i.i.d.\ class
of \cref{thm:unknown}, which is why both rules can be minimax there, but it is
the relevant regime when the two microbatches have different noise scales.
\Cref{fig:theory}(a) plots the two expectations. This is the main
non-uniqueness phenomenon: one-step minimax regret is not enough to choose
between an optimizer that stalls and one that does not.

\subsection{Beyond the paired response}

The paired response is minimax under a fixed law and requires only two
gradients obtained from one ordinary accumulation step. Three further points
mark its scope. First, the lower-bound sequence approaches zero from below,
so the tie convention affects the boundary value but not the limiting regret.
Second, the response is scalar and cannot represent matrix
geometry: a neural-network gradient has layer, row, and spectral structure.
Third, the unrestricted class in \cref{thm:unknown} includes skewed laws.
\begin{theorem}[Two-sample reversal threshold]\label{thm:reversal}
Let \(\rho=|g|/\sigma\) and \(\rho_2=\sqrt{\sqrt2-1}\approx0.6436\). For each \(0<\rho<\rho_2\)
there is an unbiased i.i.d.\ noise law of variance \(\sigma^2\) under
which every odd scale-free two-sample rule of finite normalized regret points uphill
at \(g=\rho\sigma\). For every law in \(\mathcal P_\sigma^0\), the paired
response satisfies \(g\,\E c_{\rm pair}>0\) whenever \(\rho\ge\rho_2\).
\end{theorem}

\section{The asymmetry barrier}\label{sec:asymmetry}

The fixed-law results allow noise laws that are not symmetric.  This section
asks what the best known-scale one-observation rule can guarantee when the
noise is skewed.  The answer is negative: the family of minimax rules is
confined to a narrow band, and a single unbiased two-point law makes every
member of the family point in the wrong direction for a range of signal
strengths.

\begin{theorem}[Quadratic band]\label{thm:band}
Let \(c_\sigma\) be any known-scale one-observation response that attains the
minimax value \(1/2\) in \cref{thm:known}, and set \(c(x)=c_\sigma(\sigma x)\).
Then
\begin{equation}\label{eq:band}
  x-\frac{x^{2}}{4}\;\le\;c(x)\;\le\;x+\frac{x^{2}}{4},
  \qquad x\in\R.
\end{equation}
\end{theorem}

The inequalities are pointwise and use the normalization by \(\sigma\); the
response is bounded by one.  The lower edge is attained on \(0\le x\le2\) by
the odd soft clip, and the upper edge is its reflection on \(-2\le x\le0\).
The band follows from the two least-favorable laws at \(g=\sigma\); the
proof is in \cref{app:proof-band}.

\begin{theorem}[Asymmetry barrier]\label{thm:asymmetry}
Let \(c_\sigma:\R\to[-1,1]\) be a known-scale one-observation minimax
response and set \(c(x)=c_\sigma(\sigma x)\).  The band \cref{eq:band} is a
bound on \(c(x)\), while \cref{eq:uphill} uses the raw-input rule
\(c_\sigma(g+\xi)\).
Consider the two-point noise law
\begin{equation}\label{eq:skew}
  \xi=
  \begin{cases}
    \sqrt5\,\sigma, & \text{with probability }1/6,\\[0.5ex]
    -\sigma/\sqrt5, & \text{with probability }5/6.
  \end{cases}
\end{equation}
The law is unbiased and has variance \(\sigma^{2}\).  For every such response
and every
\(0<g<(\sqrt5-2)\sigma\),
\begin{equation}\label{eq:uphill}
  \mathbb E\bigl[c_\sigma(g+\xi)\bigr]<0.
\end{equation}
In normalized units, the odd soft clip
\begin{equation}\label{eq:softclip}
  c_{\rm soft}(x)=\sign(x)
  \left[1-\left(1-\frac{\min\{|x|,\,2\}}{2}\right)^{2}\right]
\end{equation}
is itself a known-scale minimax response, attains the lower edge of
\cref{eq:band} on \([0,2]\), and satisfies
\(\mathbb E[c_{\rm soft}((g+\xi)/\sigma)]=0\) at \(g=(\sqrt5-2)\sigma\).
Thus the threshold in \cref{eq:uphill} is sharp.
\end{theorem}

\begin{proof}
The positive atom is \(g+\sqrt5\sigma>2\sigma\), and the negative atom is
\(g-\sigma/\sqrt5\).  Since \(g<(\sqrt5-2)\sigma<\sigma/\sqrt5\), the second
atom is negative.  By \cref{eq:band}, at the negative atom
\(c_\sigma(g-\sigma/\sqrt5)=c(x_-)\le x_-+x_-^{2}/4\) with
\(x_-=g/\sigma-1/\sqrt5\), while at the positive atom
\(c_\sigma(g+\sqrt5\sigma)\le1\).  Hence
\[
  \mathbb E[c_\sigma(g+\xi)]
  \le \frac16+\frac56\left(x_-+\frac{x_-^{2}}{4}\right).
\]
Writing \(u=1/\sqrt5-g/\sigma\) shows that the right-hand side is negative
exactly when
\(4-20u+5u^{2}<0\), whose smaller positive root is
\(2-4/\sqrt5\).  This is equivalent to
\(g/\sigma<\sqrt5-2\).  The normalized soft clip attains equality at both
atoms and therefore \(\mathbb E[c_{\rm soft}((g+\xi)/\sigma)]\) attains the
boundary.  That \(c_{\rm soft}\) is a known-scale minimax response and the
band \cref{eq:band} are proved in
\cref{app:proof-band}.
\end{proof}

The barrier has a simple consequence for optimization.  A negative expected
response means that the first-order change in the objective,
\(-\eta g\,\mathbb E[c_\sigma(g+\xi)]\), is positive: the step is uphill in
expectation.  The phenomenon does not require infinite variance, a heavy tail,
or a rare event.  It occurs for a bounded, unbiased, unit-variance two-point
law.  The theorem concerns one-observation responses.  The fixed-law theory is
a statement about one-step robustness; the matrix
study takes up the distance between that guarantee and language-model
training.

The soft clip also explains the shape of the admissible rules.  It is smooth,
odd, and saturates at one for \(|x|\ge2\).  Its left boundary value at
\(x=-1/\sqrt5\) is the upper edge of \cref{eq:band}; the same law therefore
produces the maximally favorable response among all minimax rules and still
fails for \(g<(\sqrt5-2)\sigma\).  The constant \(\sqrt5-2\) comes from
balancing the 1/6 positive atom at \(\sqrt5\sigma\) and the 5/6 negative atom
at \(-\sigma/\sqrt5\).

Two remarks connect the theory to the experiments.  First, the barrier is
about coordinatewise skew, not about kurtosis.  Symmetric heavy-tailed noise
does not trigger it; the convergence result in \cref{app:proof-conv} covers
that case.  Second,
the paired response has a distinct skew boundary.  It has two observations
and a different minimax value in the unrestricted class, but it does not obey the
one-observation band; \cref{thm:reversal} identifies the sharp signal-to-noise
threshold for positive alignment of the paired rule.  A practical optimizer
that is robust to both unknown scale and skew needs either a skew-aware
response or a different matrix-level inductive bias.  \Cref{sec:matrix-regret}
develops this matrix-level alternative.

\section{Controlled quadratic test}\label{sec:quadratic}

A controlled quadratic distinguishes the minimax responses.  We
minimize \(f(\theta)=\frac12\theta^2\) from \(\theta_0=2\) for 2,000
iterations, average over 64 seeds, and tune one learning rate per method and
noise model over 121 log-spaced values.  The four laws are Gaussian,
heteroscedastic symmetric (\(X=g\pm2\), \(Y=g\pm1\)), equal Rademacher, and
right-skewed exponential.  Appendix C gives the protocol and the full table.
The paired response lowers the final loss relative to sign by \(13.8\%\) under
Gaussian noise and by \(93.7\%\) under heteroscedastic symmetric noise; the
curvature cost is lower by \(23.5\%\) and \(81.1\%\), respectively.  The
oracle clip has the lowest terminal loss in three cases.  Sign wins under
equal Rademacher noise, with \(3.32\times10^{-6}\) for sign and
\(7.47\times10^{-4}\) for the oracle.  These are observed terminal-loss
rankings; the one-step criterion alone does not order terminal losses.  The
four laws serve as controlled test cases for the theory.

\section{From scalar regret to spectral optimization}\label{sec:empirical}

The scalar analysis treats one gradient coordinate under a coordinatewise box
constraint. Matrix optimization replaces this constraint with an operator-norm
constraint. Section~\ref{sec:matrix-regret} states the resulting minimax row
weighting, Section~\ref{sec:rhea} introduces the row-preconditioned optimizer
Rhea, and Section~\ref{sec:language-models} reports the
100M-parameter experiments.

\subsection{Matrix regret and optimal row weights}\label{sec:matrix-regret}

For a mean momentum \(G\in\R^{m\times n}\) and a decision
\(O\in\R^{m\times n}\), the spectral regret is
\[
R_{\mathrm{spec}}(G,O)=\|G\|_*-\langle G,O\rangle,
\qquad \|O\|_{\mathrm{op}}\leq1.
\]
The spectral oracle earns
\(\max_{\|O\|_{\mathrm{op}}\leq1}\langle G,O\rangle=\|G\|_*\).
In one dimension, this coincides with the scalar regret per unit step.

Write \(U=G+\Xi\in\R^{m\times n}\) with \(\E\Xi=0\). For
\(M=L\Sigma V^\top\) in compact singular value decomposition, define
\(\operatorname{msign}(M)=LV^\top\), with \(\operatorname{msign}(0)=0\).
The matrix counterpart of the scalar minimax problem is the following.

\begin{theorem}[Minimax row weights]\label{thm:rowminimax}
Write \(D_z=\operatorname{diag}(z)\). Fix a matrix \(B\) with nonzero rows and
known \(0<a_i\leq1\). For unknown signs \(\theta_i\in\{-1,1\}\), let
\[
G=D_\theta D_aB,\qquad U=D_YB,
\qquad \E_\theta Y_i=\theta_i a_i,
\]
where \(Y_i\in\{-1,1\}\). Allow arbitrary joint laws satisfying these
marginals. Define
\[
w_i=\frac{\|G_{i,:}\|_2^2}
{\E_\theta\|U_{i,:}\|_2^2}=a_i^2.
\]
Among all decisions based on \(U\) satisfying \(\|O\|_{\mathrm{op}}\leq1\), the
minimax decision is attained by
\[
Q_w(U)=\operatorname{msign}(D_wU).
\]
The minimax expected spectral regret is
\[
\|D_aB\|_*-\|D_wB\|_*.
\]
\end{theorem}

Relative scale invariance of the row weights, together with \(d(r)\)
nonincreasing and \(rd(r)\) nondecreasing, characterizes the power family
\(d(r)=d(1)r^{-\gamma}\) for \(0\leq\gamma\leq1\). The second condition
preserves the ordering of row lengths; Appendix~\ref{app:matrixregret} gives
the argument.

For two RMS levels \(r\) and \(Rr\), \(R>1\), with signal fractions \(w_L\)
and \(w_H\) satisfying \(1<w_L/w_H<R\), the exponent
\[
\gamma^*=\frac{\log(w_L/w_H)}{\log R}\in(0,1)
\]
makes the power rule minimax in every dimension under
Theorem~\ref{thm:rowminimax}. The rank-one heteroscedastic model in
Appendix~\ref{app:matrixregret} independently yields optimal weights
proportional to the projected signal fraction
\(g_i^2/(g_i^2+\sigma_i^2)\), where \(g_i=G_{i,:}e\) is the signed projection
onto the common signal direction and \(\sigma_i^2\) is the per-entry noise
variance. This projected fraction is distinct from the whole-row
signal fraction \(a_i^2\) in Theorem~\ref{thm:rowminimax}.
For equal projected signal magnitudes \(b\), two noise scales
\(\sigma_L<\sigma_H\), and \(\epsilon=0\), partial normalization strictly
improves on both endpoints in the limiting polar alignment criterion whenever
\(b^2>\sigma_L\sigma_H\) (Appendix~\ref{app:matrixregret}).

\subsection{Rhea}\label{sec:rhea}

The matrix result in Section~\ref{sec:matrix-regret} weights rows by an
unobserved signal fraction. Rhea replaces the unobserved signal fraction by a
power of the observed row RMS. Let \(u_t\) be the Nesterov momentum
used by Muon. Rhea
replaces the input to the Newton--Schulz iteration by
\begin{equation}\label{eq:rhea}
\begin{aligned}
  r_i&=\sqrt{\frac{1}{d_{\rm in}}\sum_{j=1}^{d_{\rm in}} u_{ij}^2},\\
  \tilde u_{ij}&=\frac{u_{ij}}{(r_i+\epsilon)^\gamma},
  \qquad
  O_t=\NS_5(\tilde u_t).
\end{aligned}
\end{equation}
and applies the Muon weight update with \(O_t\).  Here \(d_{\rm in}\) is the
input dimension of the matrix, \(\epsilon=10^{-8}\) is a numerical guard,
\(\gamma\ge0\) is the row exponent, and \(\NS_5\) is the five-step quintic
Newton--Schulz approximation.  With \(\gamma=0\), Rhea is exactly Muon.  At
zero numerical guard, \(\gamma=1\) gives every nonzero row unit RMS before
orthogonalization.  The preliminary exponent sweep in
Appendix~\ref{app:exponent} selects \(\gamma=0.75\).  The theory characterizes
the family and the conditions for an interior optimum; the exponent itself is
selected empirically.

For \(u_t=G+\Xi\) with \(\E\Xi=0\), the row RMS satisfies
\[
\E[r_i^2]=\frac{\|G_{i,:}\|_2^2}{d_{\rm in}}
+\frac{\E\|\Xi_{i,:}\|_2^2}{d_{\rm in}},
\]
so it combines signal and noise information.  Rhea uses no optimizer state
beyond Muon's momentum buffer, and its overhead is one row-wise root-mean-square
per hidden matrix.

Rhea is applied to every hidden two-dimensional weight matrix.  Embeddings and
the output projection use the auxiliary AdamW update, as in Muon.  The
baseline and Rhea use the same momentum, Newton--Schulz iteration count, and
learning-rate schedule.

\subsection{Language-model experiments}\label{sec:language-models}

The main experiment trains one 100M-parameter BPE language model per
(optimizer, seed) pair.  The model has 8 layers, width 1024, 16 heads, context
length 256, tied input/output embeddings, a vocabulary of 4096 BPE tokens, and
105,154,560 parameters.  Each step uses 384 sequences of 256 tokens
(98,304 tokens); 1B tokens correspond to 10,173 optimizer steps.  The schedule
has a linear warmup over 5\% of the steps followed by cosine decay to 10\% of
the peak learning rate.

We use three seeds.  For each seed, AdamW, Muon, and Rhea start from the same
initialization, traverse the same data order, and see the same batch
sequence.  AdamW uses learning rate \(6\times10^{-4}\), \(\beta=(0.9,0.99)\),
and weight decay \(0.02\) on all parameters.  Muon uses hidden learning rate
\(0.01\), auxiliary AdamW learning rate \(0.003\), momentum \(0.95\), and
five Newton--Schulz steps.  Rhea uses the same Muon settings with
\(\gamma=0.75\).  The learning rates are selected by a short sweep at 50M
tokens.  The primary hidden-matrix weight decay is \(0.02\) for all three
optimizers; Muon and Rhea use weight decay \(0.1\) for the auxiliary AdamW
update.  Validation loss is measured on a fixed, shared set of 4,096 windows
(1,048,576 tokens), sampled from TinyStories-validation.  We report the loss
at 250M, 500M, and 1B tokens.

\begin{table*}[t]
  \centering\small
  \caption{100M-parameter BPE TinyStories study.  Validation loss (nats per
  BPE token, lower is better) is the mean \(\pm\) standard error over three
  paired seeds.  The same nine runs are evaluated at 250M, 500M, and 1B
tokens.}
  \label{tab:scale100m}
  \begin{tabular}{@{}lccc@{}}
    \toprule
    Optimizer & 250M tokens & 500M tokens & 1B tokens\\
    \midrule
    AdamW & \(1.4800\pm0.0011\) & \(1.3437\pm0.0007\) & \(1.2450\pm0.0006\)\\
    Muon  & \(1.4227\pm0.0007\) & \(1.3163\pm0.0010\) & \(1.2077\pm0.0004\)\\
    \textbf{Rhea} & \(\mathbf{1.4143\pm0.0004}\) &
    \(\mathbf{1.3101\pm0.0004}\) & \(\mathbf{1.2030\pm0.0004}\)\\
    \bottomrule
  \end{tabular}
\end{table*}

Table~\ref{tab:scale100m} gives the result, and
\cref{fig:scale100m} in \cref{app:experiments} plots the curves.
Rhea has the lowest validation loss at every checkpoint.  At 1B tokens it
reaches \(1.2030\pm0.0004\), compared with \(1.2077\pm0.0004\) for Muon and
\(1.2450\pm0.0006\) for AdamW.  The paired difference Rhea\(-\)Muon is
\(-0.00477\) with a 95\% confidence interval \([-0.00771,-0.00184]\), and
Rhea\(-\)AdamW is \(-0.04204\) with \([-0.04321,-0.04087]\).  In relative terms
the 1B loss is \(0.4\%\) lower than Muon and \(3.4\%\) lower than AdamW.  At
500M tokens the Rhea\(-\)Muon difference is \(-0.00617\) with
\([-0.00893,-0.00342]\), and Rhea\(-\)AdamW is \(-0.03360\) with
\([-0.03732,-0.02988]\).  The margin over Muon narrows from 500M to 1B, while
the margin over AdamW grows.

The three optimizers differ in how they use the same gradient information.
AdamW adapts each coordinate separately; Muon orthogonalizes the momentum matrix and treats all rows through one
spectral rescaling.  Rhea retains Muon's orthogonalization procedure and
rescales the input rows.  The direction can change, as \cref{prop:matrix}
shows.  The 1B result shows that this row-level
structure is useful for sample efficiency.  The result is measured at a fixed
token budget, with identical forward/backward work per step.  All three
optimizers use the same batch, schedule, and evaluation windows, so the
comparison isolates the update rule.  Full settings and paired tests are in
\cref{tab:scale100m-config,tab:scale100m-tests}.

\section{Related work}\label{sec:related}

\paragraph{Optimization and scale.}
Distributionally robust regret optimization scores a step against the best
step available after seeing the true gradient
\citep{bitar2024drro, sanabria2026protect, fiechtner2025wasserstein}; the
conditional form chooses the distribution after the observation, while our
commit-first analysis fixes it before sampling.  signSGD transmits one bit per
coordinate \citep{bernstein2018signsgd}; Adam, AdaBelief, and Lion adapt a
magnitude through a running scale or a sign momentum
\citep{kingma2015adam, zhuang2020adabelief, chen2023symbolic}; and Muon
orthogonalizes the momentum of a hidden matrix
\citep{jordan2024muon, liu2025muon}.  The effective step of Adam is governed
by the signal-to-noise ratio \citep{balles2018dissecting,
reddi2018convergence}, and attention-gradient noise can be heavy-tailed
\citep{zhang2020adaptive}.  Adaptive clipping for differentially private
learning and quantile clipping estimate a threshold from data
\citep{andrew2021differentially, merad2024robust}; the paired response
instead forms an endogenous radius \(|X-Y|\).

\paragraph{Close precedents.}
GradDrop uses a sign-purity statistic equal to \((1+c_{\rm pair})/2\) for two
inputs \citep[Eq.~1]{chen2020graddrop}.  MuonEq includes the full
row-normalization endpoint up to an overall factor and numerical guards
\citep{chang2026muoneq}.  The present paper contributes the spectral regret
formulation, the minimax row-weighting theorem, the power-law characterization,
and the empirical benefit of partial row normalization.

\paragraph{Matrix structure and convergence.}
Shampoo uses a Kronecker-factored preconditioner \citep{gupta2018shampoo},
while Muon uses a short Newton--Schulz iteration.  Rhea inserts a soft row-RMS
factor before that iteration, changing relative row scales while preserving
the momentum state and the spectral update.  Smooth monotone responses admit
stationarity bounds under symmetric noise without finite moments
\citep{jakovetic2023nonlinear, armacki2025high}; the calibration in
\cref{app:proof-conv} removes the need to know the scale, and the asymmetry
barrier \cref{thm:asymmetry} identifies where that guarantee ends:
coordinatewise skew, not the tail, can make a bounded response point uphill
for small signals.

\section{Discussion}\label{sec:discussion}

The scalar theory starts from the decision left when the noise scale is
unknown. For one observation, oddness and scale invariance leave only the sign
rule, with minimax value \(1\). A second observation lowers the value to
\(3\sqrt3/8\) and gives the paired response \((X+Y)/(|X|+|Y|)\). Its
denominator turns disagreement into a radius, so normalization is endogenous
rather than a fixed threshold. Under symmetric noise the value returns to
\(1/2\), and the paired response can retain progress under heteroscedastic
noise where sign cancels.

The asymmetry barrier identifies the limit of the one-observation guarantee.
Every known-scale minimax rule lies in the band \cref{eq:band}, and the
unbiased two-point skew law makes all such rules point uphill below
\((\sqrt5-2)\sigma\). The soft clip attains the boundary. This obstruction
comes from coordinatewise skew, not from a heavy tail. The row-width analysis
in \cref{app:matrixregret} extends the reversal analysis to aggregated rows
under skewed noise.

Spectral regret replaces the coordinatewise box with the operator-norm
constraint \(\|O\|_{\mathrm{op}}\leq1\). Theorem~\ref{thm:rowminimax} weights
each row by its signal fraction under
uncertainty about row signs and gives the exact polar-factor decision
\(Q_w(U)=\operatorname{msign}(D_wU)\). Relative scale invariance and
monotonicity characterize the power-law family. When the signal-fraction ratio
lies between one and the RMS ratio, an interior exponent is minimax. For
parallel rows, it strictly improves on both endpoints. The rank-one heteroscedastic
model in \cref{app:matrixregret} gives a projected signal fraction
\(g_i^2/(g_i^2+\sigma_i^2)\), which is distinct from the whole-row fraction in
the minimax theorem. These results concern exact polar factors; the finite
Newton--Schulz iteration is an approximation analyzed in
\cref{app:matrixregret}.

Rhea turns the row-weighting structure into
an observable preconditioner: its expected squared row RMS equals the sum of
the mean squared signal and noise per entry, and the exponent controls partial
row normalization. The preliminary
sweep in \cref{app:exponent} selects \(\gamma=0.75\), and the projected-signal
model provides a testable interpretation of that choice. At 1B tokens, Rhea
reaches \(1.2030\) against \(1.2077\) for Muon and \(1.2450\) for AdamW, with
the same forward/backward work and token budget; it is also lowest at the 500M
checkpoint. The comparison measures sample efficiency rather than
computational throughput.

\section*{Impact Statement}

This paper advances the theory of robust gradient clipping and the design of
first-order optimizers for language models.  More efficient training can
reduce the energy used to develop and serve models, and it can make larger
models cheaper to study.

\section*{AI Disclosure Statement}

Generative AI tools were used throughout this project for experiment design,
implementation, data analysis, figure generation, and drafting of the
manuscript.  The authors directed the work and take full responsibility for
its content.

\bibliographystyle{icml2027}
\bibliography{references}

\newpage
\appendix
\onecolumn

\section{Proofs and alignment results}\label{app:proofs}

All proofs are coordinatewise.  We drop the coordinate index and take
\(\eta=1\); the common factor \(\eta\) cancels from the normalized regret.

\subsection{Known scale}\label{app:proof-known}

\begin{proof}[Proof of Theorem~\ref{thm:known}]
Take \(\sigma=1\).  For a response \(c\), write \(h=1-c\).  For
\(X=g+\xi\) with \(\E\xi=0\) and \(\E\xi^2\le1\), the regret is
\(g\,\E h(X)\).

\emph{Upper bound.}  For the clip \(c(x)=\clip(x,-1,1)\),
\(h(x)\le(1-x)_+\).  Put \(k=1-g\).  Scarf's bound for an unbiased
unit-variance random variable gives
\begin{equation}\label{eq:scarf}
  \E[(k-\xi)_+]\le\frac12\left(\sqrt{k^2+1}+k\right).
\end{equation}
Hence
\[
  g\bigl(1-\E c(X)\bigr)
  \le \frac g2\left(\sqrt{(1-g)^2+1}+1-g\right)\le\frac12,
\]
because \(g^2((1-g)^2+1)\le(1-g+g^2)^2\), with equality gap
\((g-1)^2\).  Thus the clip attains a normalized regret of at most \(1/2\).

\emph{Lower bound.}  Let \(S\in\{-1,1\}\) be uniform and let
\(\xi\in\{-1,1\}\) be an independent uniform sign.  Conditional on \(g=S\),
the noise has mean zero and variance one, and the observation is
\(X=S+\xi\in\{0,2S\}\).  Let \(c\) be any response.  On the event
\(X=0\), the sign \(S\) is still uniform and independent of \(c(0)\), so
\[
  \E[S\,c(0)\mid X=0]=0.
\]
The regret on \(X=0\) is therefore \(1-S\,c(0)\), which has conditional
expectation \(1\).  Since \(\Prob(X=0)=1/2\), the expected regret is at
least \(1/2\); the event \(X=2S\) contributes a nonnegative amount.
Averaging over \(S\) shows that some sign \(S\) has expected regret at least
\(1/2\).  Thus every response has worst-case normalized regret at least
\(1/2\).  The same construction uses symmetric noise, so the symmetric value
is also \(1/2\).

\emph{The sign rule.}  Let \(c(x)=\sign(x)\) with \(\sign(0)=0\), and let
\(a=g/\sigma>0\).  Cantelli's inequality gives
\[
  \Prob(X\le0)=\Prob(\xi\le-g)
  \le\frac{\sigma^2}{\sigma^2+g^2}=\frac{1}{1+a^2}.
\]
Since \(\sign(0)=0\),
\[
  1-\E\sign(X)=\Prob(X=0)+2\Prob(X<0)\le2\Prob(X\le0).
\]
Hence the normalized regret is at most
\begin{equation}\label{eq:sign-bound}
  a\bigl(1-\E\sign(X)\bigr)\le\frac{2a}{1+a^2}\le1.
\end{equation}
For the matching sequence, take symmetric Rademacher noise \(\xi=\pm\sigma\)
and \(g=(1-\epsilon)\sigma\).  Then \(X\) is negative with probability
\(1/2\) and positive with probability \(1/2\), so \(\E\sign(X)=0\) and the
normalized regret tends to \(1\).  The sign rule therefore has value \(1\).
\end{proof}

\subsection{A conditional variance ball}\label{app:proof-conditional}

The rule \cref{eq:phi} comes from an adversary that chooses the distribution
of the true gradient after seeing \(\hat g\).  Fix \(\hat g\) and a radius
\(r>0\), and consider the set
\[
  \mathcal P(\hat g,r)
  =\left\{P:\E_P[(g-\hat g)^2]\le r^2\right\}.
\]
For a step \(u\in[-\eta,\eta]\), define
\[
  W(u)=\sup_{P\in\mathcal P(\hat g,r)}
       \E_P\bigl[gu+\eta|g|\bigr].
\]
The following proposition gives the minimizer.

\begin{proposition}[Conditional regret]\label{prop:conditional}
Assume \(\hat g\ge0\); the case \(\hat g<0\) is symmetric.  Then
\[
  \inf_{u\in[-\eta,\eta]}W(u)
  =
  \begin{cases}
    \eta\sqrt{r^2-\hat g^2}, & |\hat g|\le r/\sqrt2,\\[0.5ex]
    \dfrac{\eta r^2}{2|\hat g|}, & |\hat g|>r/\sqrt2,
  \end{cases}
\]
and the minimizer is
\[
  u^*=-\eta\,\sign(\hat g)\,
  \varphi\!\left(\frac{|\hat g|}{r}\right),
\]
where
\[
  \varphi(\rho)=
  \begin{cases}
    \dfrac{\rho}{\sqrt{1-\rho^2}}, & \rho<\dfrac1{\sqrt2},\\[1.1ex]
    1, & \rho\ge\dfrac1{\sqrt2}.
  \end{cases}
\]
\end{proposition}

\begin{proof}
Write \(|g|=\max_{s=\pm1}sg\).  For any \(\lambda>0\) and any feasible \(P\),
\[
  \E_P\bigl[gu+\eta|g|\bigr]
  \le \lambda r^2+
  \max_{s=\pm1}\left\{(u+s\eta)\hat g+
  \frac{(u+s\eta)^2}{4\lambda}\right\}.
\]
This is the usual quadratic dual; the maximization over \(g\) is attained at
\(g=\hat g+(u+s\eta)/(2\lambda)\).

\emph{Case \(2\hat g^2\le r^2\).}  Put \(a=\sqrt{r^2-\hat g^2}\) and let
\(P^*\) place mass \(1/2\) at each of \(\pm a\).  Then
\(\E[(g-\hat g)^2]=a^2+\hat g^2=r^2\) and \(\E|g|=a\), so
\(W(u)\ge\eta a\).  Let \(u^*=-\eta\hat g/a\), which lies in
\([-\eta,\eta]\) because \(\hat g\le a\).  At \(\lambda=\eta/(2a)\), both
terms in the maximum equal \(\eta(a^2-\hat g^2)/(2a)\), and the dual bound
is \(\eta a\).  Thus \(u^*\) is optimal and
\[
  -u^*/\eta=\frac{\hat g}{\sqrt{r^2-\hat g^2}}
  =\frac{\rho}{\sqrt{1-\rho^2}},\qquad \rho=\hat g/r\le1/\sqrt2.
\]

\emph{Case \(2\hat g^2>r^2\).}  Let \(P^*\) put mass
\(1-r^2/(4\hat g^2)\) at \(\hat g\) and the rest at \(-\hat g\).  This law
has variance \(r^2\) around \(\hat g\) and mean
\(\hat g(1-r^2/(2\hat g^2))>0\), so
\(W(u)\ge\eta r^2/(2\hat g)\) at \(u=-\eta\).  With \(\lambda=\eta/(2\hat g)\)
and \(u=-\eta\), the two terms in the dual maximum are \(0\) and
\(-2\eta\hat g+2\eta\hat g=0\); the dual bound is exactly
\(\eta r^2/(2\hat g)\).  Hence \(u^*=-\eta\) is optimal and
\(-u^*/\eta=1\).
\end{proof}

The response in \cref{prop:conditional} is odd, increasing, and saturates at
one.  The two regimes meet at \(|\hat g|=r/\sqrt2\), where
\(\rho/\sqrt{1-\rho^2}=1\).  For a conditional ambiguity set, this is the
regret-optimal update; it is not the commit-first clip of
\cref{thm:known}.

\subsection{Unknown scale}\label{app:proof-unknown}

We work with \(\sigma=1\).  For one observation, scale equivariance and
oddness force \(c(x)=a\sign(x)\) for some \(-1\le a\le1\).  If \(a<1\), the
ratio \(g(1-a)/\sigma\) diverges as \(g/\sigma\to\infty\); if \(a=-1\), the
ratio diverges for the same reason.  The only finite candidate is \(a=1\),
and \cref{eq:sign-bound} fixes its value at \(1\).  This proves the
one-observation row of \cref{tab:minimax}.

For two observations, the following argument gives the lower bounds and the matching upper bounds.
\begin{proof}[Two-observation lower bounds for Theorem~\ref{thm:unknown}]
Restore the scale \(\sigma>0\) and take \(g>0\) by oddness. Write
\[
 c_{\rm pair}(X,Y)=\frac{X+Y}{|X|+|Y|},\qquad
 c_{\rm sum}(X,Y)=\sign(X+Y),
\]
with \(c_{\rm pair}(0,0)=\sign(0)=0\).
Every odd scale-free response \(c\) of finite normalized regret satisfies
\(c(x,x)=\sign(x)\) for \(x\ne0\). Indeed, for noiseless data,
\(c(g,g)=c(1,1)\) for all \(g>0\). If \(c(1,1)<1\), then
\(g(1-c(1,1))/\sigma\) is unbounded. Oddness fixes the negative diagonal.
For any \(q\in(0,1)\), put \(p=1-q\) and use the noise law
\begin{equation}\label{eq:pair-extreme}
 \frac{\xi}{\sigma}=
 \begin{cases}
 -\sqrt{p/q} & \text{with probability } q,\\
 \phantom{-}\sqrt{q/p} & \text{with probability } p.
 \end{cases}
\end{equation}
It has mean zero and variance one in these units. For
\(0<g/\sigma<\sqrt{p/q}\), the two low observations coincide at a strictly
negative input with probability \(q^2\). They force response \(-1\).
The other responses are at most one, so the normalized regret is at least
\(2q^2g/\sigma\). Taking \(g/\sigma\uparrow\sqrt{p/q}\) gives
\(2q^{3/2}\sqrt{1-q}\), maximized at \(q=3/4\) with value \(3\sqrt3/8\). The symmetric choice
\(q=1/2\) gives \(1/2\). Approaching from below avoids any convention at
the origin.
\end{proof}

\begin{lemma}[Two-mass reduction]\label{lem:reduction}
Suppose \(X,Y\) are i.i.d.\ with mean \(g>0\), variance at most \(\sigma^2\),
and \(\Prob(X\le0)>0\). Write \(D=(1-\E c_{\rm pair}(X,Y))/2\).
There are \(q\in(0,1)\), \(p=1-q\), and \(0\le t<p\) such that
\begin{equation}\label{eq:reduction}
 D\le q^2+2qpt,\qquad
 \frac{g}{\sigma}\le\frac{p-t}{\sqrt{pq}} .
\end{equation}
\end{lemma}
\begin{proof}
Let \(u=\Prob(X\le0)\), \(v=1-u\). Let \(A\) have the law of \(-X\) given
\(X\le0\) and \(B\) the law of \(X\) given \(X>0\), independently.
Two positive observations cost zero. Two nonpositive observations contribute
at most \(u^2\) to \(D\), including the tie at zero. On mixed pairs the
half-loss is \(A/(A+B)\). Concavity in \(A\), with \(a=\E A\), gives
\[
 D\le u^2+2uv\,\E\frac{A}{A+B}
 \le u^2+2uv\left(1-\E\frac{B}{a+B}\right).
\]
Set \(b=\E B^2/\E B\), \(p=v\E B/b\), and \(q=1-p\). Then \(0<p\le v\)
and \(q\ge u\). Cauchy--Schwarz applied to
\(B=\sqrt{B/(a+B)}\sqrt{B(a+B)}\) gives
\[
 \E\frac{B}{a+B}\ge
 \frac{(\E B)^2}{a\E B+\E B^2}=\frac{\E B}{a+b}.
\]
Consequently, for \(\alpha=ua/q\le a\),
\begin{align*}
 D&\le u^2+2u(v-p)+2up\,\frac{a}{a+b}\\
  &\le q^2+2qp\,\frac{\alpha}{\alpha+b}.
\end{align*}
Indeed \(q=u+v-p\) and \(q\alpha=ua\).
The two masses \(q,p\) at \(-\alpha,b\) preserve the mean
\(pb-q\alpha=g\). Their second moment is at most the original one, since
\(pb^2=v\E B^2\) and \(q\alpha^2\le u\E A^2\). Thus
\(pq(\alpha+b)^2\le\sigma^2\). Taking \(t=\alpha/(\alpha+b)\) gives
\(g=(p-t)(\alpha+b)\), proving both claims.
\end{proof}

\begin{proof}[Upper bound for the paired rule under general noise]
If \(X>0\) almost surely, the regret is zero. Otherwise Lemma~\ref{lem:reduction}
bounds half the normalized regret by
\begin{equation}\label{eq:F}
 \frac{gD}{\sigma}\le
 F(q,t)=\frac{(q^2+2qpt)(p-t)}{\sqrt{pq}} .
\end{equation}
When \(q\ge1/2\), the numerator is concave in \(t\) and its derivative at zero
is \(q(2p^2-q)\le0\). Hence \(F(q,t)\le q^{3/2}\sqrt{1-q}\le3\sqrt3/16\).
For \(q\le1/2\), set \(s=t/p\). Then
\[
 F(q,t)=\sqrt{pq}\,(1-p+2p^2s)(1-s).
\]
At each \(s\in[0,1]\), the last two factors form a convex function of
\(p\in[1/2,1]\). Its endpoint values are \((1-s^2)/2\) and
\(2s(1-s)\), both at most \(1/2\). Thus \(F\le1/4\) on this range.
Doubling yields
\begin{equation}\label{eq:pair-upper}
 \E c_{\rm pair}(X,Y)\ge1-\frac{3\sqrt3\,\sigma}{8g}.
\end{equation}
\end{proof}

\begin{lemma}[Conditional alignment]\label{lem:sym}
Let \(X=g+\xi_1\), \(Y=g+\xi_2\), where \(\xi_1,\xi_2\) are independent
and symmetric about zero. Conditional on their magnitudes \(A,B\), for
\(g>0\) we have
\begin{equation}\label{eq:drift}
 \E[c_{\rm pair}(X,Y)\mid A,B]\ \ge\
 \min\!\left\{1,\frac{g}{A+B}\right\},
\end{equation}
with right-hand side one at \(A+B=0\).
\end{lemma}
\begin{proof}
Order \(A/g,B/g\) as \(a\ge b\ge0\). Conditional on the magnitudes we may
use two independent fair signs, also at zero. Averaging the four responses
gives \(H=1-\E[c_{\rm pair}\mid A,B]\) as follows.
\[
 H=\begin{cases}
  0 & a\le1,\ b<1,\\
  1/4 & a=b=1,\\
  a(a-1)/(a^2-b^2) & a>1,\ b\le1,\\
  1-1/(a+b) & b>1.
 \end{cases}
\]
In the third case the two terms with a negative first observation give
\((a-1)((a+b)^{-1}+(a-b)^{-1})/2\). Subtracting this expression
from \(1-1/(a+b)\) gives \(b(1-b)/(a^2-b^2)\ge0\).
For \(b>1\) the two equal-sign responses cancel and the mixed responses
sum to \(4/(a+b)\). Thus \(H\le(1-1/(a+b))_+\), with zero at \(a+b=0\).
\end{proof}

\begin{proof}[Symmetric upper bound in \cref{thm:unknown}]
For \(z>0\), \((1-1/z)_+\le z/4\) by \((z-2)^2\ge0\). Applying this to
\eqref{eq:drift} gives
\begin{equation}\label{eq:pair-upper-sym}
 g(1-\E c_{\rm pair})\le\frac{\E|\xi_1|+\E|\xi_2|}{4}\le\frac{\sigma}{2}.
\end{equation}
This proves the symmetric upper bound.
\end{proof}

\begin{proof}[Upper bound for \(c_{\rm sum}\) in \cref{thm:unknown}]
Let \(W(x,y)=\mathbf 1\{x+y\le0\}\), \(d(x)=\E W(x,Y)\) and
\(e=\E d(X)\). Exchangeability gives
\[
 \E[Xd(X)]=\tfrac12\E[(X+Y)W(X,Y)]\le0,
 \qquad ge\le-\operatorname{Cov}(X,d(X))\le\sigma\sqrt{\operatorname{Var}(d(X))}.
\]
To bound the variance, take \(n\) independent copies \(X_i\) and join
distinct vertices \(i,j\) when \(X_i+X_j\le0\). Write \(D_i\) for the degree
divided by \(n-1\) and \(\overline D\) for its sample mean. The maximum
degree variance theorem of Caro and Yuster\footnote{Y.~Caro and R.~Yuster,
Graphs with Large Variance, \emph{Ars Combinatoria} \textbf{57}
(2000), 151--162.} gives, for every realization,
\[
 n^{-1}\sum_{i=1}^n(D_i-\overline D)^2\le 27/256+o(1)
 \qquad(n\to\infty).
\]
Conditionally on \(X_i\), \(D_i\) is an average of independent Bernoulli
variables with mean \(d(X_i)\). Thus \(\E(D_i-d(X_i))^2\le1/[4(n-1)]\).
It follows that \(\E D_1^2\to\E d(X)^2\) and
\(\overline D\to e\) in mean square, the latter by comparison with the
average of \(d(X_i)\). Taking expectations and limits proves
\(\operatorname{Var}(d(X))\le27/256\).
Counting ties as full errors now gives
\(g(1-\E c_{\rm sum})/\sigma\le 2ge/\sigma\le3\sqrt3/8\).
\end{proof}

\begin{proof}[Proof of Theorem~\ref{thm:reversal}]
For \(\rho<\rho_2\), choose
\(1/\sqrt2<q<1/(1+\rho^2)\) in \eqref{eq:pair-extreme}. Both low observations
are negative and coincide with probability \(q^2>1/2\). The diagonal
condition implies \(\E c\le1-2q^2<0\).

Conversely, let \(g>0\) and suppose \(\E c_{\rm pair}\le0\). Then \(D\ge1/2\) in
Lemma~\ref{lem:reduction}, so \(q^2+2qpt\ge1/2\). If \(q\ge1/\sqrt2\),
\(\rho\le\sqrt{p/q}\le\rho_2\). For \(q<1/\sqrt2\), substituting
\(t\ge(1/2-q^2)/(2pq)\) into \eqref{eq:reduction} gives
\[
 \rho\le B(q):=
 \frac{(2q-1)(2q^2-2q+1)}{4[q(1-q)]^{3/2}} .
\]
Since \(B'(q)=(3-10q(1-q))/(8[q(1-q)]^{5/2})>0\), this is at most
\(B(1/\sqrt2)=\rho_2\). Equality in the threshold comparison would
require \(q=1/\sqrt2\) and \(t=0\). Then \(\alpha=0\) in
Lemma~\ref{lem:reduction}, so all nonpositive observations equal zero.
The event \(X=Y=0\) has probability \(u^2>0\) and contributes only
\(u^2/2\) to \(D\). This makes the first inequality in
\eqref{eq:reduction} strict, contradicting \(D\ge1/2=q^2\).
Reflection covers negative \(g\).
\end{proof}

The heteroscedastic example in \cref{sec:unknown} is a direct calculation.
With \(X=g\pm2\) and \(Y=g\pm1\), the four sign combinations give sums
\(2g+3,2g+1,2g-1,2g-3\).  For \(0<g<1/2\), exactly two are positive, so
\(\E\sign(X+Y)=0\).  The paired response on the same four cases is
\[
  1,\quad \frac{2g+1}{3},\quad \frac{2g-1}{3},\quad -1,
\]
and their average is
\[
  \frac14\left(1+\frac{2g+1}{3}+\frac{2g-1}{3}-1\right)=\frac g3.
\]
This establishes the non-uniqueness statement and the heterogeneous
progress calculation.

\subsection{The quadratic band and the soft clip}\label{app:proof-band}

\begin{proof}[Proof of Theorem~\ref{thm:band}]
Fix the noise scale and express observations in units of \(\sigma\).
The two laws uniform on \(\{0,2\}\) and \(\{0,-2\}\) for the normalized
observation force \(c(0)=0\) and \(c(\pm2)=\pm1\). Indeed the first requires
\(c(0)+c(2)\ge1\) and the second \(c(0)+c(-2)\le-1\).

Set \(h=1-c\) and \(Q(x)=(1-x/2)^2\). For any fixed \(x\) and small
\(\delta>0\), put mass \(\delta\) at \(x\), mass \(w\) at \(z\), and the rest
at zero, where
\[
 w=\frac{(1-\delta x)^2}{2-\delta x^2},\qquad
 z=\frac{2-\delta x^2}{1-\delta x}.
\]
These probabilities are feasible since \(w\to1/2\). The resulting variable
\(Z\) has \(\E Z=1\), \(\E Z^2=2\), so
\(\E h(Z)\le1/2=\E Q(Z)\). Because \(h(0)=Q(0)=1\) and \(h(z)\ge0\),
\[
 \delta[h(x)-Q(x)]\le wQ(z)=O(\delta^2).
\]
Dividing by \(\delta\) and taking the limit yields the lower bound for
all \(x\). The reflected rule \(x\mapsto-c(-x)\) is also minimax. Its
lower bound yields the upper bound in \eqref{eq:band}.
\end{proof}

\begin{proof}[Minimaxity and sharpness of the soft clip in Theorem~\ref{thm:asymmetry}]
Write \(Z=X/\sigma\), \(a=g/\sigma>0\), and \(\rho_1=\sqrt5-2\).
To establish minimax regret, let \(h=1-c_{\rm soft}\). For \(0<a\le2\) use
\(h(x)\le(1-x/2)^2\), which follows directly from \eqref{eq:softclip}. Thus
\[
 a\,\E h(Z)\le\frac{a((2-a)^2+1)}4
 =\frac12+\frac{(a-1)^2(a-2)}4\le\frac12 .
\]
For \(a\ge2\) use \(h(x)\le(a-x)^2/(2a)\). For \(x\le0\) the right side
dominates \(1-x\ge h(x)\). For \(0\le x\le2\) it increases with \(a\ge2\)
from \(h(x)\), and for \(x\ge2\) we have \(h(x)=0\).
Consequently \(a\,\E h(Z)\le\operatorname{Var}(Z)/2\le1/2\).

To prove positive alignment above the threshold, set \(b=2\sqrt5-2\). The quadratic
\[
 L(x)=1-\frac{(x-b)^2}{6}
\]
minorizes \(c_{\rm soft}(x)\) on the whole line. On \([-2,0]\), \(c_{\rm soft}-L\) is convex
with a double zero at \(4/\sqrt5-2\). On \([0,2]\) it is concave with
nonnegative endpoint values. Outside these intervals, \(L(x)\le-1\)
for \(x\le-2\) and \(L(x)\le1\) for \(x\ge2\). Therefore
\[
 \E c_{\rm soft}(Z)\ge 1-\frac{(a-b)^2+1}{6}>0\qquad(\rho_1<a\le1/2).
\]
For \(a>1/2\), positivity follows from the minimax risk bound. Oddness of
\(c_{\rm soft}\) gives the negative-signal result by reflection.
\end{proof}

\subsection{Alignment after row scaling}\label{app:rhea-alignment}

The following result bounds how row scaling changes the alignment of the
momentum with its polar factor.

\begin{proposition}[Sharp alignment after row scaling]\label{prop:matrix}
Let \(U=DZ\ne0\) for a diagonal matrix with
\(0<a\le D_{ii}\le b\). Write \(Z=L\Sigma V^\top\) in compact singular
value decomposition and \(Q=LV^\top\). Then
\begin{equation}\label{eq:matrix}
 \frac{\langle U,Q\rangle}{\|U\|_*}\ \ge\
 \frac{2\sqrt{ab}}{a+b}.
\end{equation}
For \eqref{eq:rhea} with \(U=u_t\), \(Z=\tilde u_t\), \(\epsilon=0\), positive row
RMS values and \(0\le\gamma\le1\), put \(R=\max_i r_i/\min_i r_i\).
The lower bound becomes \(2R^{\gamma/2}/(1+R^\gamma)\) and is sharp
over matrix dimensions at each fixed \(R,\gamma\).
\end{proposition}

\begin{proof}
Set \(H=(ZZ^\top)^{1/2}=L\Sigma L^\top\). Then
\(\langle U,Q\rangle=\operatorname{tr}(DH)\) and
\(\|U\|_*=\|DH\|_*\), since \(UU^\top=DH^2D\). Factoring
\(DH=(DH^{1/2})H^{1/2}\) and using the nuclear norm bound by the product
of the two Frobenius norms gives
\[
 \|U\|_*^2\le \operatorname{tr}(D^2H)\operatorname{tr}H .
\]
Let \(s=\operatorname{tr}(DH)/\operatorname{tr}H\). Since
\(D_{ii}^2\le(a+b)D_{ii}-ab\), the squared ratio in \eqref{eq:matrix}
is at least
\[
 \frac{s^2}{(a+b)s-ab}\ge\frac{4ab}{(a+b)^2},
\]
where the last inequality is \(((a+b)s-2ab)^2\ge0\). This is the
Kantorovich angle bound (K.~Gustafson,
\emph{Linear Algebra and its Applications} \textbf{296} (1999), 143--151) applied to the row weights.

For sharpness, take a rank-one matrix whose rows are \(v\) or \(Rv\)
for a vector \(v\) of unit RMS. Let the ratio of the number of large rows
to the number of small rows approach \(R^{\gamma-2}\). In \(Z\) the two
row types are \(v\) and \(R^{1-\gamma}v\). The ratio of the total diagonal weight in \(H\) on large rows to
that on small rows tends to
\(R^{\gamma-2}R^{2(1-\gamma)}=R^{-\gamma}\), since \(H\) is proportional
to \(ZZ^\top\) at rank one. Thus \(a=1\), \(b=R^\gamma\) and
\(s\to2ab/(a+b)\). The norm bound is exact at rank one and the diagonal
inequality is tight at both endpoints.
\end{proof}

\paragraph{Finite orthogonalization.}
In exact arithmetic the five-step map has the form
\(O=L\operatorname{diag}(h_j)V^\top\). The \(h_j\) result from applying
\(x\mapsto x(3.4445-4.7750x^2+2.0315x^4)\) five times to each positive
normalized singular value. They remain positive since the quadratic
in \(x^2\) has negative discriminant and positive leading coefficient.
Writing \(\ell_j\) for column \(j\) of \(L\) gives
\[
 \langle U,O\rangle=\sum_j\Sigma_{jj}h_j\,\ell_j^\top D\ell_j
 \ \ge\ (\min_j h_j)\,\frac{2\sqrt{ab}}{a+b}\|U\|_* .
\]
For a step on the unit operator-norm ball, use \(O/\max_j h_j\). The
retained fraction is then at least the product of the row factor in
\eqref{eq:matrix} and \(\min_j h_j/\max_j h_j\). This compares directions
against the momentum before weight decay and aspect-ratio scaling.

\subsection{Signal, scale and spectral regret}
\label{app:matrixregret}

\begin{proof}[Proof of Theorem~\ref{thm:rowminimax}]
Give the unknown signs independent uniform priors and choose conditionally
independent observations with
\(\Pr(Y_i=\theta_i\mid\theta)=(1+a_i)/2\). Then
\(\E[\theta_i\mid Y]=a_iY_i\), and consequently
\[
\E[G\mid U]=D_wU.
\]
Spectral and nuclear norm duality gives the maximum conditional expected gain
\(\|D_wU\|_*=\|D_wB\|_*\). Subtracting from the oracle gain gives a Bayes
lower bound on worst-case regret.

For arbitrary fixed positive weights \(d\), sign equivariance gives
\[
\operatorname{msign}(D_dU)=D_Y\operatorname{msign}(D_dB).
\]
Therefore, for every admissible joint law,
\[
\E_\theta\langle G,\operatorname{msign}(D_dU)\rangle
=\langle D_wB,\operatorname{msign}(D_dB)\rangle.
\]
Setting \(d=w\) attains the lower bound for every parameter.
\end{proof}

\paragraph{Why a power of the row RMS?}
Consider a positive weight \(d(r)\) depending only on the row RMS. Invariance
of relative weights to a common change of units implies
\[
\frac{d(cr)}{d(cs)}=\frac{d(r)}{d(s)}
\qquad(c,r,s>0).
\]
Require \(d(r)\) to be nonincreasing and \(rd(r)\) to be nondecreasing, so
that the correction preserves the ordering of row lengths. Then \(d(r)/d(1)\)
is multiplicative, and its logarithm in logarithmic coordinates is additive
and monotone. Hence
\[
d(r)=d(1)r^{-\gamma},\qquad 0\leq\gamma\leq1.
\]
This characterizes the power family in \eqref{eq:rhea} at zero numerical
guard.

For two RMS levels \(r\) and \(Rr\), \(R>1\), suppose their signal fractions
satisfy \(1<w_L/w_H<R\). Then
\[
\gamma^*=\frac{\log(w_L/w_H)}{\log R}\in(0,1)
\]
makes the power rule minimax in every dimension under
Theorem~\ref{thm:rowminimax}, since \(r_i^{-\gamma^*}\propto w_i\). When the
rows are parallel, strict Cauchy--Schwarz gives a strict improvement over both
endpoints.

\begin{proposition}[Alignment under heteroscedastic noise]
\label{prop:rowalignment}
Let \(G=ge^\top\), where \(\|e\|_2=1\), and suppose the entries of \(\Xi\) are
independent, centered, with row variances \(\sigma_i^2\) and uniformly
bounded fourth moments. Assume \(|g_i|\leq C\), \(0<c\leq\sigma_i\leq C\), and
\(g\neq0\). As \(n\to\infty\) and \(n/m\to0\), for deterministic positive
weights uniformly bounded above and away from zero,
\[
\frac{\langle G,\operatorname{msign}(D_dU)\rangle}
{\|G\|_*}
=A(d)+O_{\Prob}\left(n^{-1/2}+\sqrt{n/m}\right),
\]
where
\[
A(d)=\frac{\sum_i d_i g_i^2}
{\|g\|_2\sqrt{\sum_i d_i^2(g_i^2+\sigma_i^2)}}.
\]
The same conclusion holds for the observed row weights
\((r_i+\epsilon)^{-\gamma}\) with fixed \(\gamma\in[0,1]\),
\(\epsilon\geq0\), and \(d_i=(\sigma_i+\epsilon)^{-\gamma}\) in \(A(d)\).
Zero rows remain zero.
\end{proposition}

\begin{proof}
Treat the rows \(u_i,z_i\) of \(U,Z\) as column vectors, where \(z_i=b_iu_i\)
and \(b_i=d_i\) or \((r_i+\epsilon)^{-\gamma}\). Put
\[
T=Z^\top Z/m,\qquad
\lambda=m^{-1}\sum_i d_i^2(g_i^2+\sigma_i^2).
\]
Independence and the fourth-moment assumption give
\(\E(r_i^2-\sigma_i^2)^2=O(n^{-1})\) and uniformly bounded fourth moments of
all unit projections of \(u_i\).

On \(r_i\geq c/2\), the first two powers of the weight are Lipschitz functions
of \(r_i\). The complementary event has exponentially small probability, by
applying Markov's inequality to \(\exp(-s\sum_j U_{ij}^2)\) for sufficiently
small fixed \(s>0\). On that event \(\|z_i\|_2=O(\sqrt n)\) even at zero
guard. Cauchy--Schwarz therefore gives, uniformly in unit \(q\),
\[
\E(q^\top z_i)=d_i g_i q^\top e+O(n^{-1/2}),
\]
\[
\E(q^\top z_i)^2
=d_i^2\{\sigma_i^2+g_i^2(q^\top e)^2\}
+O(n^{-1/2}),
\]
and \(\E|q^\top z_i|^4=O(1)\).

Consequently \(\|(\E T-\lambda I)e\|_2=O(n^{-1/2})\). Independence of the rows
gives
\[
\E\|(T-\E T)e\|_2^2
\leq m^{-2}\sum_i
\E[\|z_i\|_2^2(z_i^\top e)^2]
=O(n/m).
\]
For \(Q=\operatorname{msign}(Z)\), use \(Z/\sqrt m=QT^{1/2}\) to obtain
\[
\left\|Qe-\frac{Ze}{\sqrt{m\lambda}}\right\|_2
\leq\frac{\|(T-\lambda I)e\|_2}{\lambda}.
\]
Projecting onto \(g/\|g\|_2\) and applying the first-moment estimate gives the
stated result, since the variance of the projected average is \(O(1/m)\).
\end{proof}

\paragraph{Optimal weights and efficiency.}
By Cauchy--Schwarz, the maximizer of \(A(d)\) is proportional to
\[
w_i=\frac{g_i^2}{g_i^2+\sigma_i^2},
\qquad
A^*=\frac{\sqrt{\sum_i g_i^2w_i}}{\|g\|_2}.
\]
Rows with \(g_i=0\) have \(w_i=0\) and may be assigned zero weight; dropping
them does not change \(A^*\).
Muon corresponds to
\[
A(1)=\left(1+\frac{\sum_i\sigma_i^2}{\|g\|_2^2}\right)^{-1/2}.
\]
For the remaining indices, assume all signal fractions and candidate weights
are strictly positive, and let
\(\rho=\max_i(d_i/w_i)/\min_i(d_i/w_i)\).
Then
\[
\frac{A(d)}{A^*}\geq\frac{2\sqrt\rho}{1+\rho}.
\]
Indeed, put \(p_i=d_i\sqrt{g_i^2+\sigma_i^2}\) and
\(q_i=g_i^2/\sqrt{g_i^2+\sigma_i^2}\).
The efficiency is the cosine between \(p\) and \(q\), and the inequality
follows by summing
\((p_i-lq_i)(uq_i-p_i)\geq0\), where \(l\) and \(u\) are the minimum and
maximum ratios \(p_i/q_i\). This recovers the Kantorovich factor in
Proposition~\ref{prop:matrix}.

For two groups with noise scales \(\sigma_L<\sigma_H\) and signal fractions
\(w_L,w_H\), put \(R=(\sigma_H+\epsilon)/(\sigma_L+\epsilon)\).
The optimal exponent for \(A(d)\) in the power family is
\[
\gamma^*=\clip\left(
\frac{\log(w_L/w_H)}{\log R},0,1\right).
\]
This follows because the angle between \(p\) and \(q\) decreases up to
\(d_L/d_H=w_L/w_H\) and increases thereafter. Partial normalization strictly
improves on either endpoint when \(1<w_L/w_H<R\). With equal signal magnitudes
\(b>0\) and zero guard, this occurs precisely when
\(b^2>\sigma_L\sigma_H\).

In the low-signal limit \(|g_i|=b\sigma_i^\beta\), \(b\downarrow0\), at zero
guard, the optimal exponent converges to
\[
\gamma^*=\clip(2-2\beta,0,1).
\]
Thus \(\beta=5/8\) predicts \(\gamma^*=3/4\) in this regime.

\paragraph{Finite Newton--Schulz iteration.}
Let \(h\) denote the fivefold scalar polynomial of
\cref{app:rhea-alignment}, and put \(\nu=m^{-1}\sum_i d_i^2\sigma_i^2\) and
\(\delta_{mn}=n^{-1/2}+\sqrt{n/m}\). For the five-step map with Frobenius
initialization in exact arithmetic,
\[
\frac{\langle G,\NS_5(Z)\rangle}{\|G\|_*}
=h\left(\sqrt{\frac{\lambda}{(n-1)\nu+\lambda}}\right)A(d)
+O_{\Prob}(\delta_{mn}/\sqrt n).
\]
Indeed, \(\NS_5(Z)=Qh(T^{1/2}/\sqrt{\operatorname{tr}T})\). The preceding
moment bounds give \(\operatorname{tr}T/n=\nu+O_{\Prob}(\delta_{mn})\).
Expanding in an eigenbasis of \(T\), the Lipschitz continuity of \(h\) bounds
the directional approximation error by
\[
\frac{\operatorname{Lip}(h)\|(T-\lambda I)e\|_2}
{\sqrt{\lambda\operatorname{tr}T}}.
\]
The multiplier depends on the row weights. This expression measures the raw
gain before aspect-ratio scaling and weight decay.

\begin{proposition}[Asymmetry and row width]
\label{prop:rowskew}
Take independent entries with the noise law of
Theorem~\ref{thm:asymmetry}. Let \(G_{ij}=t\sigma/\sqrt n\), \(t>0\), and
\(Z_{i,:}=U_{i,:}/(r_i+\epsilon)^\gamma\), with \(0<\gamma<1\). For fixed
\(n\), as \(m\to\infty\), the exact polar factor and the five-step map have
negative limiting expected alignment with \(G/\|G\|_*\) for \(0<t<t_n\), zero
at \(t_n\), and positive alignment above. The threshold is unique and
satisfies
\[
t_n=\frac{2\gamma}{(1+\epsilon/\sigma)\sqrt{5n}}
+O(n^{-1}).
\]
\end{proposition}

\begin{proof}
Normalize observations by \(\sigma\) and put \(\eta_0=\epsilon/\sigma\). Let
\(K\sim\operatorname{Binomial}(n,1/6)\) count positive noise atoms. Define
\[
u_+=t/\sqrt n+\sqrt5,\qquad
u_-=t/\sqrt n-1/\sqrt5,
\]
\[
x_k=\frac{ku_++(n-k)u_-}{\sqrt n},
\qquad
r_k^2=\frac{ku_+^2+(n-k)u_-^2}{n}.
\]
The expected scaled projection is
\[
F_n(t)=\E\left[\frac{x_K}{(r_K+\eta_0)^\gamma}\right].
\]
At zero signal, \(x_K\) is centered and strictly increasing in \(K\), while
the weight strictly decreases. Hence \(F_n(0)<0\). Furthermore,
\[
\frac{d}{dt}\frac{x_k}{(r_k+\eta_0)^\gamma}
=(r_k+\eta_0)^{-\gamma}
\left(1-\frac{\gamma x_k^2}{nr_k(r_k+\eta_0)}\right)>0,
\]
since \(x_k^2\leq nr_k^2\). The summand extends continuously at a zero row.
Thus \(F_n\) has a unique positive zero.

For \(e=\mathbf1_n/\sqrt n\), permutation invariance makes \(e\) an
eigenvector of \(M=\E[zz^\top]\) with eigenvalue
\(\lambda_e=\E[(z^\top e)^2]>0\). The law of large numbers and the
directional estimate in Proposition~\ref{prop:rowalignment} give
\[
\frac{\langle G,Q\rangle}{\|G\|_*}
\longrightarrow\frac{\sigma^{1-\gamma}F_n(t)}{\sqrt{\lambda_e}}.
\]
The five-step map multiplies this limit by the positive factor
\(h(\sqrt{\lambda_e/\operatorname{tr}M})\). Both scores are uniformly
bounded, so expectations converge.

Finally, let \(f(s)=(\sqrt s+\eta_0)^{-\gamma}\). The standardized third
moment is \(\mu_3=4/\sqrt5\). Direct expansion gives
\[
\E[x_K(r_K^2-1)]
=\mu_3/\sqrt n+(2t+t^3)/n.
\]
Taylor expansion, using \(\E(r_K^2-1)^4=O(n^{-2})\), yields
\[
F_n(t)=f(1)t+f'(1)\mu_3/\sqrt n+O(n^{-1})
\]
uniformly for \(0\leq t\leq1\). Substitution of
\(f'(1)/f(1)=-\gamma/[2(1+\eta_0)]\) gives the result.
\end{proof}

At \(n=1024\), \(\gamma=3/4\) and zero numerical guard, evaluation of the
binomial expectation gives \(t_n=0.021024\), corresponding to a
per-coordinate signal-to-noise threshold of \(0.000657\). Row aggregation
reduces the asymmetry threshold at a rate determined by the row width.

\section{Convergence and radius calibration}\label{app:proof-conv}

The commit-first rule uses \(\sigma\), which is unknown in training.  A
practical rule has to estimate a radius from the observations themselves.
The radius obtained from half-batch differences gives a stationarity
guarantee when the noise is symmetric.  The guarantee makes no finite-moment
assumption, so it covers the heavy-tailed noise often seen in language-model
gradients \citep{zhang2020adaptive}.

Let \(\psi(g;r)=\sign(g)\,\varphi(|g|/r)\) for \(r>0\), where \(\varphi\) is
the conditional response \cref{eq:phi}, and let
\[
  S(x;r)=|x|\min\left\{\frac{|x|}{r},\,\frac{1}{\sqrt2}\right\},
  \qquad r>0,
\]
with \(S(x;0)=|x|/\sqrt2\).  For \(r>0\), the measure \(S\) equals \(x^2/r\)
for \(|x|\le r/\sqrt2\) and \(|x|/\sqrt2\) above that value.  We use three
assumptions.
\begin{itemize}[leftmargin=*,itemsep=1pt,topsep=2pt]
\item \textbf{A1 (smoothness and lower bound).} \(f\ge f^*\) and
\[
  f(y)\le f(x)+\nabla f(x)^\top(y-x)
  +\frac12\sum_i L_i(y_i-x_i)^2
\]
for all \(x,y\).
\item \textbf{A2 (conditional symmetry).} Conditionally on the past, each
noise coordinate \(\xi_{t,i}\) is symmetric about zero.  No moment bound is
imposed.
\item \textbf{A3 (radius covers noise).} \(r_{t,i}\) is determined by the past
and
\[
  p=\inf_{t,i}\Pr\left(
  |\xi_{t,i}|\le \frac{r_{t,i}}{\sqrt2}\,\middle|\,\text{past}
  \right)>0.
\]
\end{itemize}

\begin{proposition}[Descent with a calibrated radius]\label{prop:conv}
Under A1--A3, set \(\eta=\sqrt{2\Delta/(\Lone T)}\), where
\(\Delta=f(\theta_1)-f^*\) and \(\Lone=\sum_i L_i\).  The iteration
\(\theta_{t+1,i}=\theta_{t,i}-\eta\,\psi(\hat g_{t,i};r_{t,i})\) satisfies
\begin{equation}\label{eq:conv}
  \frac1T\sum_{t=1}^T\mathbb E\left[
  \sum_i S\bigl(\nabla_i f(\theta_t);r_{t,i}\bigr)\right]
  \le \frac{2}{p}\sqrt{\frac{2\Delta\Lone}{T}}.
\end{equation}
\end{proposition}

The descent lemma behind \cref{prop:conv} is the following one-coordinate
statement.  It uses only symmetry of the noise.

\begin{lemma}[Expected descent]\label{lem:descent}
Let \(r>0\), \(0<\tau\le r\), and let \(\psi\) be odd, nondecreasing,
bounded by one, equal to \(\pm1\) outside \([-\tau,\tau]\), and satisfying
\(\psi(b)-\psi(a)\ge(b-a)/r\) for \(-\tau\le a\le b\le\tau\).  If
\(\xi\) is symmetric about zero, then for every real \(g\),
\begin{equation}\label{eq:descent}
  \E\bigl[g\,\psi(g+\xi)\bigr]
  \ge \frac12\,|g|\,\frac{\min\{|g|,\tau\}}{r}\,
  \Pr\bigl(|\xi|\le\tau\bigr)\ge0.
\end{equation}
\end{lemma}

\begin{proof}
Take \(g>0\); the case \(g<0\) follows from oddness.  By symmetry and
oddness,
\[
  \E[\psi(g+\xi)]
  =\tfrac12\,\E\bigl[\psi(g+|\xi|)-\psi(|\xi|-g)\bigr].
\]
Write \(a=|\xi|\).  The bracket is nonnegative because \(\psi\) is
nondecreasing and odd.  On the event \(a\le\tau\), monotonicity gives
\(\psi(g+a)\ge\psi(a)\), while the slope condition on \([-\tau,\tau]\)
gives
\[
  \psi(a)-\psi\bigl(\max\{a-g,-\tau\}\bigr)
  \ge\frac{a-\max\{a-g,-\tau\}}{r}
  =\frac{\min\{g,a+\tau\}}{r}
  \ge\frac{\min\{g,\tau\}}{r}.
\]
Integrating over \(a\le\tau\) and dropping the nonnegative contribution from
\(a>\tau\) yields \cref{eq:descent}.
\end{proof}

The function \(\psi(g;r)=\sign(g)\varphi(|g|/r)\) satisfies the lemma with
\(\tau=r/\sqrt2\).  Its slope is \(r^2/(r^2-g^2)^{3/2}\ge1/r\) on
\([-\tau,\tau]\) and it saturates at one.  The hard clip
\(\sign(g)\min\{|g|/r,1\}\) satisfies the lemma with \(\tau=r\) and gives
constants at least as good.  Since
\[
  \frac12\,|g|\,\frac{\min\{|g|,\tau\}}{r}
  =\frac12\,|g|\,\frac{\min\{|g|,r/\sqrt2\}}{r}
  =\frac12 S(g;r),
\]
\cref{eq:descent} with \(\tau=r/\sqrt2\) is the expected-descent inequality
used in the main text.

\begin{proof}[Proof of \cref{prop:conv}]
Let \(\hat g_{t,i}=\nabla_i f(\theta_t)+\xi_{t,i}\).  By A1 and
\(|\psi|\le1\),
\[
  f(\theta_{t+1})
  \le f(\theta_t)-\eta\sum_i\nabla_i f(\theta_t)\,
  \psi(\hat g_{t,i};r_{t,i})
  +\frac{\eta^2}{2}\Lone.
\]
Taking expectations and using \cref{eq:descent} with A3,
\[
  \E\left[\sum_i\nabla_i f(\theta_t)\,\psi(\hat g_{t,i};r_{t,i})
  \,\middle|\,\text{past}\right]
  \ge\frac p2\sum_i S\bigl(\nabla_i f(\theta_t);r_{t,i}\bigr).
\]
Summing over \(t\) and telescoping gives
\[
  \frac{\eta p}{2}\sum_{t=1}^T
  \E\left[\sum_i S\bigl(\nabla_i f(\theta_t);r_{t,i}\bigr)\right]
  \le \Delta+\frac{\eta^2}{2}\Lone T.
\]
With \(\eta=\sqrt{2\Delta/(\Lone T)}\), the right-hand side is \(2\Delta\),
and dividing by \(T\) yields \cref{eq:conv}.
\end{proof}

\subsection{Half-batch running median}\label{app:calibration}

For the calibration argument, assume independent half-batch errors with
symmetric coordinate laws, with the pairs drawn independently over time from
a common state-independent law. Split each minibatch into halves with
gradients \(g'_t=\nabla f(\theta_t)+\xi'_t\) and
\(g''_t=\nabla f(\theta_t)+\xi''_t\).  The full-batch mean is
\(\bar g_t=(g'_t+g''_t)/2\), with noise
\(\bar\xi_t=(\xi'_t+\xi''_t)/2\), and
\[
  D_t=\frac12|g'_t-g''_t|
\]
has the same law as \(|\bar\xi_t|\).  Let \(q^-_i\) and \(q^+_i\) be the
lower and upper quartiles of \(|\bar\xi_{1,i}|\).  Choose an odd integer
\(W\ge8\ln(2nT/\delta)\) and let \(Q_{t,i}\) be the median of \(W\) past
values \(D_{t-W,i},\ldots,D_{t-1,i}\).  Initialize the window with \(W\)
preceding differences.  Set \(\psi(x;0)=\sign(x)\) and
\(r_{t,i}=\sqrt2\,Q_{t,i}\).

\begin{lemma}[Median concentration]\label{lem:median}
For every \(t,i\),
\[
  \Pr\bigl(Q_{t,i}<q^-_i\bigr)\le e^{-W/8},
  \qquad
  \Pr\bigl(Q_{t,i}>q^+_i\bigr)\le e^{-W/8}.
\]
\end{lemma}

\begin{proof}
The event \(Q_{t,i}<q^-_i\) requires more than \(W/2\) of the window values
to lie below \(q^-_i\), each with probability at most \(1/4\).  Hoeffding's
inequality bounds this event by \(e^{-2W(1/4)^2}=e^{-W/8}\).  The upper tail
is identical.
\end{proof}

Under the sampling assumption, the \(W\) window values are i.i.d. copies of
\(D_{t,i}\).  Define
\[
  \mathcal G=\bigcap_{t,i}\{q^-_i\le Q_{t,i}\le q^+_i\}.
\]
By the lemma and a union bound, \(\Prob(\mathcal G)\ge1-2nTe^{-W/8}\).

Let \(R_i=\sqrt2\,q^+_i\) and
\[
  B=8\left(\frac{\Delta}{\eta T}+\frac{\eta\Lone}{2}\right).
\]
Write \(g_{ti}=\nabla_i f(\theta_t)\) and
\(\bar g_{t,i}=g_{ti}+\bar\xi_{t,i}\), and let \(\mathcal F_t\) denote the
history before the current draw.  The indicator
\(I_{ti}=\mathbf 1\{q_i^-\le Q_{t,i}\le q_i^+\}\) is
\(\mathcal F_t\)-measurable.  When \(I_{ti}=1\), the conditional probability
of \(|\bar\xi_{t,i}|\le Q_{t,i}\) is at least \(1/4\) and
\(r_{t,i}\le R_i\).  Lemma~\ref{lem:descent} and monotonicity of \(S\) in the
radius give
\[
  \E[g_{ti}\psi(\bar g_{t,i};r_{t,i})\mid\mathcal F_t]
  \ge \tfrac18 I_{ti} S(g_{ti};R_i).
\]
When \(I_{ti}=0\), symmetry and monotonicity give nonnegative drift.  At zero
radius the same bound follows by retaining the atom at zero noise and pairing
opposite nonzero errors.  Taking expectations in the smoothness inequality
and telescoping gives
\[
  \frac{\eta}{8}\sum_{t,i}\E[I_{ti}S(g_{ti};R_i)]
  \le \Delta+\frac{\eta^2 T}{2}\Lone.
\]
Since \(\mathbf 1_{\mathcal G}\le I_{ti}\) for every \(t,i\), dividing by
\(\eta T/8\) and using the definition of \(B\) proves the following bound.
\begin{equation}\label{eq:conv-event}
  \E\left[
  \mathbf 1_{\mathcal G}\frac1T\sum_{t=1}^T\sum_i
  S\bigl(\nabla_i f(\theta_t);R_i\bigr)\right]
  \le B.
\end{equation}

The bound is a statement over the event, not a conditional expectation.
For any \(\delta'\in(0,1)\), Markov's inequality applied to the nonnegative
left-hand side of \cref{eq:conv-event} gives
\[
  \frac{1}{T}\sum_{t=1}^T\sum_i
  S\bigl(\nabla_i f(\theta_t);R_i\bigr)
  \le \frac{B}{\delta'}
\]
with probability at least \(1-\Prob(\mathcal G^c)-\delta'\).  With this
choice of \(W\), the first exceptional probability is at most \(\delta\),
and the rate is the same \(T^{-1/2}\) rate as
\cref{prop:conv}, with the constant \(8/\delta'\).

The construction uses no radius parameter.  It uses the same two half-batch
gradients that define the paired response and the noise-difference estimate.
The convergence result is for the smooth \(\varphi\) response; the hard clip
\[
  \psi_{\rm clip}(g;r)=\sign(g)\min\{|g|/r,1\}
\]
also satisfies \cref{lem:descent} with \(\tau=r\) and hence inherits the same
stationarity bound.

\subsection{Stationarity of the paired update}\label{app:paired-conv}

The paired response also has a direct stationarity guarantee under symmetric
noise.

\begin{proposition}[Stationarity of the paired update]\label{prop:stationarity}
Suppose \(f:\R^d\to\R\) is bounded below by \(f_*\) and satisfies
\[
 f(\theta+u)\le f(\theta)+\nabla f(\theta)^\top u+
 \tfrac12\sum_{i=1}^d L_i u_i^2,\qquad L_i\ge0.
\]
At time \(t\), write \(g_{ti}=\partial_i f(\theta_t)\). Conditional on the past
\(\mathcal F_t\), each coordinate has observations \(X_{ti}=g_{ti}+\xi_{ti}\)
and \(Y_{ti}=g_{ti}+\zeta_{ti}\) with independent symmetric errors.
Suppose that for some constants \(R_i>0\), \(\pi>0\),
\[
 \Prob(|\xi_{ti}|+|\zeta_{ti}|\le R_i\mid\mathcal F_t)\ge\pi
 \qquad\text{for all }t,i .
\]
Put \(\Delta=f(\theta_1)-f_*>0\) and \(L_\Sigma=\sum_i L_i>0\).
The update \(\theta_{t+1,i}=\theta_{t,i}-\eta c_{\rm pair}(X_{ti},Y_{ti})\) with
\(\eta=\sqrt{2\Delta/(T L_\Sigma)}\) satisfies
\begin{equation}\label{eq:stat}
 \frac1T\sum_{t=1}^T\E\sum_{i=1}^d
 \min\!\left\{|g_{ti}|,\frac{g_{ti}^2}{R_i}\right\}
 \le \frac1\pi\sqrt{\frac{2\Delta L_\Sigma}{T}} .
\end{equation}
\end{proposition}
\begin{proof}
Use Lemma~\ref{lem:sym} conditionally, with reflection for negative derivatives.
On the moderate-noise event, the conditional alignment given the magnitudes
is at least \(\min\{|g_{ti}|,g_{ti}^2/R_i\}\). On its complement it is
nonnegative. Thus the expected descent term in the smoothness inequality
is at least \(\eta\pi\) times the expected sum in \eqref{eq:stat}. The
quadratic cost is at most \(\eta^2 L_\Sigma/2\) per iteration.
Telescoping and dividing by \(\eta\pi T\) gives
\(\pi^{-1}(\Delta/(\eta T)+\eta L_\Sigma/2)\). Substitution proves the claim.
\end{proof}

\section{Experimental details}\label{app:experiments}

\subsection{Controlled quadratic}

\begin{table}[H]
  \centering\small
  \caption{Controlled stochastic quadratic.  Entries are means over 64 seeds
  at each method's best learning rate.  The curvature cost is
  \(\frac12\eta^2\overline{c^2}\) over the final 200 iterations.  The oracle
  clip uses the true noise variance of the two-observation average.}
  \label{tab:quadratic}
  \begin{tabular}{@{}lccc@{}}
    \toprule
    Noise & Method & Final loss & Curvature cost\\
    \midrule
    Gaussian & sign & \(7.00\times10^{-4}\) & \(3.59\times10^{-6}\)\\
             & paired & \(\mathbf{6.03\times10^{-4}}\) & \(\mathbf{2.74\times10^{-6}}\)\\
             & oracle clip & \(5.15\times10^{-4}\) & \(2.23\times10^{-6}\)\\
    \midrule
    \shortstack{Heteroscedastic\\symmetric} &
    sign & \(3.68\times10^{-2}\) & \(6.42\times10^{-5}\)\\
              & paired & \(\mathbf{2.32\times10^{-3}}\) & \(\mathbf{1.21\times10^{-5}}\)\\
              & oracle clip & \(1.47\times10^{-3}\) & \(7.63\times10^{-6}\)\\
    \midrule
    \shortstack{Equal\\Rademacher} &
    sign & \(\mathbf{3.32\times10^{-6}}\) & \(\mathbf{1.46\times10^{-6}}\)\\
               & paired & \(1.38\times10^{-3}\) & \(5.27\times10^{-6}\)\\
               & oracle clip & \(7.47\times10^{-4}\) & \(3.07\times10^{-6}\)\\
    \midrule
    Asymmetric & sign & \(\mathbf{1.31\times10^{-2}}\) & \(6.16\times10^{-6}\)\\
               & paired & \(2.29\times10^{-2}\) & \(5.79\times10^{-6}\)\\
               & oracle clip & \(5.29\times10^{-3}\) & \(4.86\times10^{-6}\)\\
    \bottomrule
  \end{tabular}
\end{table}

The quadratic uses \(f(\theta)=\frac12\theta^2\), \(\theta_0=2\), 2,000
iterations, and 64 seeds.  The learning-rate grid contains 121 values spaced
logarithmically from \(10^{-5}\) to \(0.5\).  Each method is evaluated at
every grid point with common random numbers.  The Gaussian laws use
\(\xi_1,\xi_2\sim\mathcal N(0,1)\); the heteroscedastic laws use
\(\xi_1\in\{\pm2\}\) and \(\xi_2\in\{\pm1\}\) uniformly and independently;
the Rademacher laws use \(\xi_1,\xi_2\in\{\pm1\}\) uniformly; and the skewed
law is \(\xi=e-1\) with \(e\sim\mathrm{Exp}(1)\).  The oracle clip uses the
true standard deviation of \((X+Y)/2\):
\[
  \sigma_{\rm avg}=\frac12\sqrt{\operatorname{Var}\xi_1+
  \operatorname{Var}\xi_2}.
\]
The curvature cost in \cref{tab:quadratic} is
\(\frac12\eta^2\overline{c^2}\) over the last 200 iterations, where
\(\overline{c^2}\) is the mean of the squared response on that window.
\begin{figure}[H]
  \centering
  \includegraphics[width=\textwidth]{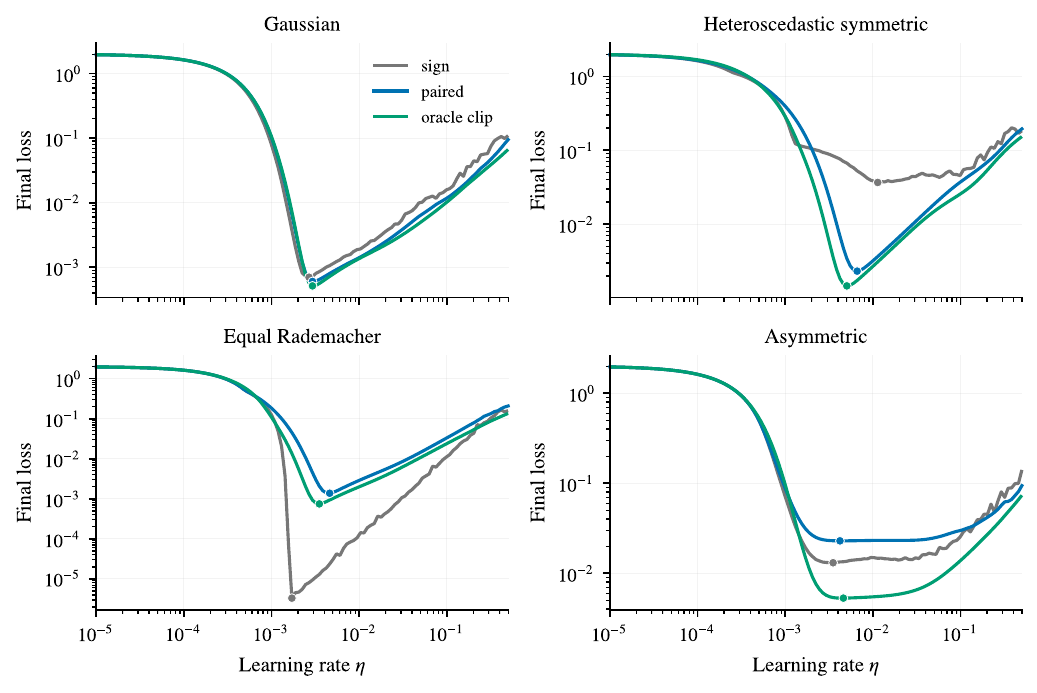}
  \caption{Final loss as a function of the tuned learning rate in the
  controlled quadratic.  The paired response tracks the oracle clip under
  symmetric noise and is worse than sign under skew and equal Rademacher
  noise.}
  \label{fig:quadratic}
\end{figure}

\subsection{Exponent selection and ablations}\label{app:exponent}

The preliminary experiment uses a character-level Transformer with 6 layers,
width 256, 4 heads, context length 256, batch 32, tied input/output
embeddings, and 4.82M parameters, trained for 1,200 steps on a 95/5 split of
TinyStories-valid.  It is a one-seed exploratory protocol.  The archive
contains 103 matching 4.82M-parameter runs at 1,200 steps, including repeats.
The preliminary experiment and the larger BPE evaluation use different
tokenizations and share TinyStories validation text.

\begin{table}[H]
  \centering\small
  \caption{Exponent selection on the 4.82M-parameter character model (one seed,
  1,200 steps).  Validation loss is nats per character; lower is better.}
  \label{tab:discovery}
  \begin{tabular}{@{}lcc@{}}
    \toprule
    \(\gamma\) & Validation loss\\
    \midrule
    \(0\)     & 0.7914\\
    \(0.50\)  & 0.7868\\
    \(0.625\) & 0.7895\\
    \textbf{\(0.75\)} & \textbf{0.7821}\\
    \(0.875\) & 0.7884\\
    \(1.00\)  & 0.7877\\
    \bottomrule
  \end{tabular}
\end{table}

The six-point sweep in \cref{tab:discovery} selects \(\gamma=0.75\) as the
best tested exponent.  The complete table of rejected optimizer variants and
the underlying records are in the accompanying code-and-results archive.

\subsection{100M-parameter study}

The model is an 8-layer, 1024-wide, 16-head Transformer with context length
256, tied input/output embeddings, a 4096-token byte-level BPE vocabulary, and
105,154,560 parameters.  Each step uses 384 sequences of 256 tokens, or
98,304 tokens; 1B tokens correspond to 10,173 steps.  The learning-rate
schedule has a 5\% linear warmup followed by cosine decay to 10\% of the peak.
The study uses three paired seeds.  Validation loss is measured on the same
4,096 windows (1,048,576 tokens) for every run.

\begin{table}[H]
  \centering\small
  \caption{Settings for the 100M-parameter BPE study.  The model, data,
  schedule, and seeds are shared across the three optimizers.}
  \label{tab:scale100m-config}
  \begin{tabular}{@{}lccc@{}}
    \toprule
    Setting & AdamW & Muon & Rhea\\
    \midrule
    Hidden learning rate & \(6\times10^{-4}\) & \(0.01\) & \(0.01\)\\
    Auxiliary learning rate & --- & \(0.003\) & \(0.003\)\\
    First/second-moment betas & \((0.9,0.99)\) & \((0.9,0.99)\) & \((0.9,0.99)\)\\
    Momentum & --- & \(0.95\) & \(0.95\)\\
    Newton--Schulz steps & --- & \(5\) & \(5\)\\
    Row exponent & --- & --- & \(0.75\)\\
    Weight decay & \(0.02\) (all) & \(0.02\) (hidden) & \(0.02\) (hidden)\\
    Auxiliary weight decay & --- & \(0.1\) & \(0.1\)\\
    \bottomrule
  \end{tabular}
\end{table}

The learning rates were selected by a short sweep at 50M tokens.  AdamW used
\(3\times10^{-4}\), \(6\times10^{-4}\), and \(10^{-3}\); Muon and Rhea used
\(0.01\) and \(0.02\).  The selected settings are those in
\cref{tab:scale100m-config}.  All runs use bf16 autocast and the same
two-microbatch accumulation.  The optimization runs on the same fixed data
order and batch sequence for each seed.

The paired comparison is computed from the per-seed differences.  With
\(d_s=L_{\mathrm{Rhea},s}-L_{\mathrm{baseline},s}\), the reported interval is a
95\% \(t\) interval with two degrees of freedom, and the \(p\)-value is the
lower-tail probability of the paired \(t\) statistic, equivalently a one-sided
test for \(\mathbb E[d]<0\).  \Cref{tab:scale100m-tests} gives the mean
differences and p-values at the three checkpoints; the 500M and 1B intervals
are in the main text.

\begin{figure}[H]
  \centering
  \includegraphics[width=\textwidth]{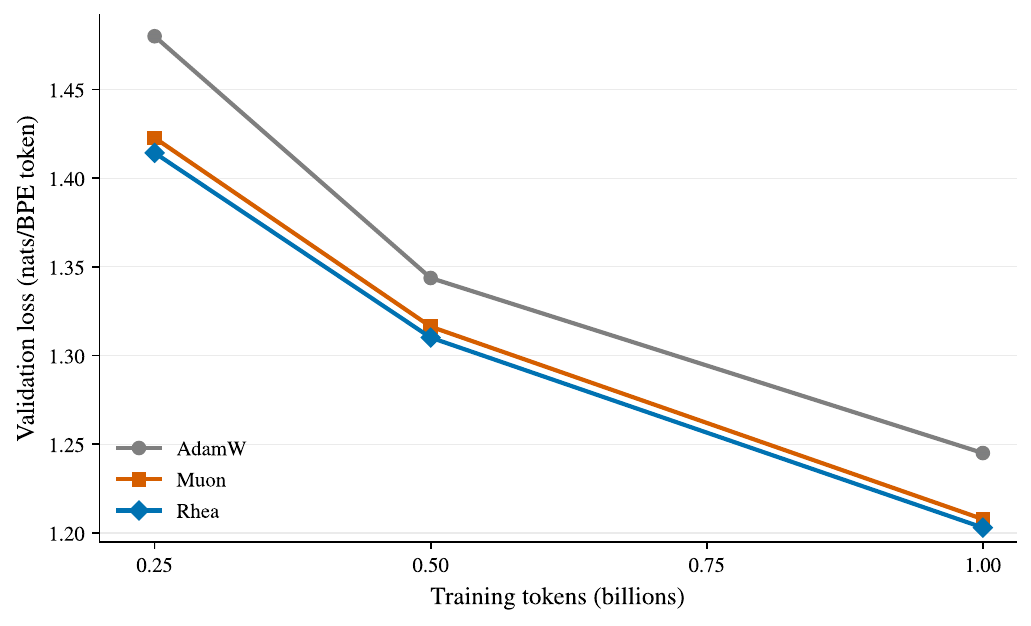}
  \caption{Validation loss of AdamW, Muon, and Rhea at 250M, 500M, and 1B
  training tokens.  Shaded bands and error bars show one standard error over
  three paired seeds.}
  \label{fig:scale100m}
\end{figure}

\begin{table}[H]
  \centering\small
  \caption{Paired validation-loss differences in the 100M study.  Negative
  means Rhea is better.  The rows are the same nine runs.  The \(p\)-values
  are one-sided paired \(t\)-tests with two degrees of freedom.}
  \label{tab:scale100m-tests}
  \begin{tabular}{@{}lcccc@{}}
    \toprule
    Tokens & Rhea\(-\)Muon & \(p\) & Rhea\(-\)AdamW & \(p\)\\
    \midrule
    250M & \(-0.00846\) & \(0.0080\) & \(-0.06575\) & \(1.46\times10^{-4}\)\\
    500M & \(-0.00617\) & \(0.0053\) & \(-0.03360\) & \(3.30\times10^{-4}\)\\
    1B   & \(-0.00477\) & \(0.0099\) & \(-0.04204\) & \(2.09\times10^{-5}\)\\
    \bottomrule
  \end{tabular}
\end{table}

The 1B loss is \(1.2030\pm0.0004\) for Rhea, \(1.2077\pm0.0004\) for Muon, and
\(1.2450\pm0.0006\) for AdamW.  The learning curves in
\cref{fig:scale100m} use the same checkpoints as
\cref{tab:scale100m}.  The per-seed logs record validation losses.  The
evaluation code uses NumPy seed 1234567 to generate the 4,096 validation
windows.  The supplied archive omits weights and explicit window indices.

\end{document}